\documentclass[12pt]{amsart}

\usepackage{amsfonts,amssymb,enumerate,bm,hhline,makecell,array,mathtools,float}
\restylefloat{table}
\usepackage{mathrsfs}
\usepackage{comment}
\usepackage[normalem]{ulem}
\usepackage[colorlinks=true,citecolor=blue, urlcolor=blue, linkcolor=blue 
]{hyperref}
\usepackage{amscd}
\usepackage[shortlabels]{enumitem}
\setlist[itemize]{noitemsep,nolistsep,topsep=-3pt}
\setlist[enumerate]{noitemsep,nolistsep,topsep=-3pt}
\usepackage{tensor}
\usepackage{tikz}
\usetikzlibrary{calc,trees,arrows,chains,shapes.geometric,%
	decorations.pathreplacing,decorations.pathmorphing,shapes,%
	matrix,shapes.symbols}
\tikzset{
	>=stealth',
	punktchain/.style={
		rectangle,
		rounded corners,
		draw=black, thick,
		minimum height=3em,
		text centered,
		on chain},
	line/.style={draw, thick, <-},
	element/.style={
		tape,
		top color=white,
		bottom color=blue!50!black!60!,
		minimum width=8em,
		draw=blue!40!black!90, very thick,
		text width=10em,
		minimum height=3.5em,
		text centered,
		on chain},
	every join/.style={->, thick,shorten >=1pt},
	decoration={brace},
	tuborg/.style={decorate},
	tubnode/.style={midway, right=2pt},
}
\usepackage{tikz-cd}
\usetikzlibrary{calc,matrix,patterns,shadings,backgrounds,fit}
\pgfdeclarelayer{myback}
\pgfsetlayers{myback,background,main}

\usepackage{extarrows}
\usepackage[new]{old-arrows}
\usepackage[toc,page]{appendix}
\usepackage[all,ps,cmtip,rotate]{xy}
\usepackage{color}

\allowdisplaybreaks

\def\cL{\mathscr{L}}
\def\cO{\mathscr{O}}

\def\cP{\mathscr{P}}

\def\C{\ensuremath{\mathbb{C}}}

\def\Q{\ensuremath{\mathbb{Q}}}
\def\R{\ensuremath{\mathbb{R}}}
\def\Z{\ensuremath{\mathbb{Z}}}

\def\ba{\ensuremath{\mathbf{a}}}
\def\bv{\ensuremath{\mathbf{v}}}
\def\bw{\ensuremath{\mathbf{w}}}
\def\be{\ensuremath{\mathbf{e}}}
\def\bff{\ensuremath{\mathbf{f}}}

\DeclareMathOperator{\Amp}{Amp}
\DeclareMathOperator{\Aut}{Aut}

\DeclareMathOperator{\Br}{Br}

\DeclareMathOperator{\coh}{coh}

\newcommand{\Db}{\mathrm{D^{b}}}

\def\div{\mathop{\rm div}\nolimits}

\DeclareMathOperator{\Fix}{Fix}

\DeclareMathOperator{\GL}{GL}

\DeclareMathOperator{\Hom}{Hom}
\DeclareMathOperator{\Id}{Id}

\DeclareMathOperator{\NS}{NS}

\DeclareMathOperator{\Pic}{Pic}

\DeclareMathOperator{\PR}{PR}

\DeclareMathOperator{\rk}{rk}

\DeclareMathOperator{\Spec}{Spec}
\DeclareMathOperator{\Stab}{Stab}

\DeclareMathOperator{\Sing}{Sing}

\DeclareMathOperator{\Sym}{Sym}

\theoremstyle{plain}
\newtheorem{lemm}{Lemma}[section]
\newtheorem{theo}[lemm]{Theorem}
\newtheorem{coro}[lemm]{Corollary}
\newtheorem{prop}[lemm]{Proposition}

\newtheorem*{claim*}{Claim}

\theoremstyle{definition}

\newtheorem{rema}[lemm]{Remark}

\makeatletter
\@namedef{subjclassname@2020}{%
  \textup{2020} Mathematics Subject Classification}
\makeatother

\def\K3n{K3$^{[n]}$-type}

\title[Classification of Enriques manifolds]{The classification of Enriques manifolds of $\mathrm{K3}^{[n]}$-type}

\begin{document}

\author[E.~Macr\`i]{Emanuele Macr\`i}
\address{\parbox{0.9\textwidth}{Universit\'e Paris-Saclay, CNRS, Laboratoire de Math\'ematiques d'Orsay\\[1pt]
Rue Michel Magat, B\^at. 307, 91405 Orsay, France
\vspace{1mm}}}
\email{{emanuele.macri@universite-paris-saclay.fr}}

\author[G.~Mongardi]{Giovanni Mongardi}
\address{\parbox{0.9\textwidth}{
Alma Mater Studiorum, Universit\`a di Bologna,\\[1pt]
Piazza di porta san Donato 5, 40126 Bologna, Italia
\vspace{1mm}}}
\email{giovanni.mongardi2@unibo.it}

\thanks{E.M.~ was partially supported by the ERC Synergy grant ERC-2020-SyG-854361-HyperK; G.M.~ was partially supported by the PRIN2020 research grant 2020KKWT53, by the PRIN2022
research grant 2022PEKYBJ, and is a member of the INDAM-GNSAGA}

\begin{abstract}
We show that an Enriques manifold whose universal covering is a hyper-K\"ahler manifold of \K3n is always associated to an Enriques surface.
More precisely, we show that a group of automorphisms of prime order on a hyper-K\"ahler manifold $X$ of \K3n has always fixed points, unless the order is 2, $X$ is isomorphic to a moduli space of Bridgeland stable twisted complexes on a K3 surface $S$, and the involution is induced from a fixed point free involution on $S$ preserving all numerical data.
\end{abstract}

\maketitle

\setcounter{tocdepth}{1}
\tableofcontents


\section{Introduction}\label{sec:intro}

Enriques manifolds were introduced in~\cite{BNWS:Enriques,OS:Enriques1} as a higher-dimensional generalization of Enriques surfaces. 
A general definition has been proposed recently in~\cite{BCS:Logarithmic}: an \emph{Enriques manifold} is a smooth complex projective variety $Z$ with $q(Z)=0$ and whose canonical bundle $\omega_Z$ is torsion and non-trivial. The torsion index of the canonical bundle is called the \emph{index} of the Enriques manifold and coincides with the order of its fundamental group.

In this paper we are interested in the classification of \emph{Enriques manifolds of $\mathrm{K3}^{[n]}$-type}, namely those whose universal cover is a hyper-K\"ahler manifold deformation equivalent to the Hilbert scheme of points on a K3 surface.
Examples of Enriques manifolds of $\mathrm{K3}^{[n]}$-type were constructed as quotients of Hilbert schemes of points (or more generally moduli spaces of stable sheaves) starting from a K3 surface which is the universal cover of an Enriques surface (see~\cite[Proposition 4.1 \& Theorem 5.3]{OS:Enriques1}).
Moreover, by~\cite[Proposition 3.1 \& 3.3]{OS:Enriques2}, these examples also form locally complete families.
Our main result shows that in fact these are the only examples: all Enriques manifolds of $\mathrm{K3}^{[n]}$-type are of this form.

\subsection{Fixed point free automorphism groups}\label{subsec:IntroAutHK}

While the motivation for this paper is the classification of Enriques manifolds, the actual result is about cyclic groups of automorphism of a projective hyper-K\"ahler manifold and their fixed locus.

To state our result, we first briefly recall the construction from~\cite{OS:Enriques1}, which is reviewed in Section~\ref{sec:Bridgeland} (in particular, Proposition~\ref{prop:OS}).
The data is the following tuple of objects $(S,\iota,\beta,\bv,\sigma)$, where:
\begin{enumerate}[{\rm (i)}]
    \item\label{enum:Enriques4} $S$ is a K3 surface;
    \item\label{enum:Enriques5} $\iota\in\Aut(S)$ is a fixed point free involution on $S$;
    \item\label{enum:Enriques1} $\beta\in\Br(S)$ is a Brauer class on $S$ such that
    \begin{itemize}
        \item $\iota^*\beta=\beta$, and
        \item the induced autoequivalence $\iota^*\in\Aut(\Db(S,\beta))$ satisfies $(\iota^*)^2=\Id$;
    \end{itemize} 
    \item\label{enum:Enriques2} $\bv\in \widetilde{H}^{1,1}(S,\beta,\Z)$ is a primitive vector such that
    \begin{itemize}
        \item $\iota^*\bv=\bv$, and
        \item $\bv^2\geq0$;
    \end{itemize}
    \item\label{enum:Enriques3} $\sigma\in\Stab^\dagger(S,\beta)$ is a Bridgeland stability condition on $\Db(S,\beta)$ such that
    \begin{itemize}
        \item $\iota^*\sigma=\sigma$, and
        \item $\sigma$ is $\bv$-generic.
    \end{itemize}
\end{enumerate}

Conditions~\ref{enum:Enriques4} and~\ref{enum:Enriques5} can be rephrased by saying that $S$ is the universal cover of the Enriques surface $T\coloneqq S/\iota$ and $\iota$ is the Enriques involution; we denote by $\varpi\colon S\to T$ the quotient map.
By~\ref{enum:Enriques2} and~\ref{enum:Enriques3}, the moduli space $M\coloneqq M_{(S,\alpha),\sigma}(\bv)$ of $\sigma$-semistable objects with fixed phase and Mukai vector $\bv$ is a hyper-K\"ahler manifold of $\mathrm{K3}^{[n]}$-type, where $n\coloneqq \frac{\bv^2+2}{2}\geq1$.
Moreover, by~\ref{enum:Enriques1}, $\iota^*$ induces an involution on $M$, which we denote by $\iota_{M}$.
The key observation is that it is easy to check whether $\iota_M$ has fixed points.
In fact, an object $E\in\Db(S,\beta)$ gives a fixed point $[E]\in M$ if and only if there exists a Brauer class $\beta_T\in\Br(T)$ and an object $E_T\in\Db(T,\beta_T)$ such that $\beta=\varpi^*\beta_T$ and $E\cong\varpi^*E_T$.
It becomes then essentially a numerical criterion to check whether $\iota_M$ has no fixed points (see Remark~\ref{rmk:Numerical}, when $\beta$ is trivial).

We say that a pair $(X,\varphi)$, where $X$ is a smooth projective hyper-K\"ahler manifold and $\varphi\in\Aut(X)$ is an involution, is \emph{induced by an Enriques involution} if it comes from the above construction, namely if it is isomorphic to $(M_{(S,\alpha),\sigma}(\bv),\iota_M)$ and in addition $\varphi$ is fixed point free.
By~\cite[Proposition 3.3]{OS:Enriques2}, any small deformation of a pair $(X,\varphi)$ induced by an Enriques involution is still induced by an Enriques involution: this gives locally complete families of dimension~10.

Our main theorem is the following.

\begin{theo}\label{thm:Main}
Let $X$ be a smooth complex projective hyper-K\"ahler manifold of $\mathrm{K3}^{[n]}$-type and let $\varphi\in\Aut(X)$ be an automorphism of finite prime order $p\geq 2$.
\begin{enumerate}[{\rm (a)}]
    \item\label{enum:Main1} If $p\neq2$, then $\varphi$ has fixed points.
    \item\label{enum:Main2} If $p=2$, then $\varphi$ does not have fixed points if and only if a general deformation of $(X,\varphi)$ is induced by an Enriques involution.
\end{enumerate}
\end{theo}

Informally, all pairs $(X,\varphi)$ as in Theorem~\ref{thm:Main}\ref{enum:Main2} are specializations of pairs induced by an Enriques involution.
It could be possible that Theorem~\ref{thm:Main} holds in the stronger form that all $(X,\varphi)$ are induced by an Enriques involution, but our argument only gives the general case.

The proof of Theorem~\ref{thm:Main} involves different techniques, from birational geometry, to the explicit study of moduli spaces using Bridgeland stability conditions, and classification of lattices.
To give a quick idea, given $(X,\varphi)$ as in the statement and $n\geq2$, we look at the action of $\varphi$ on $H^2(X,\Z)$ and at its extension to the Markman--Mukai lattice $\Lambda_X$ via the embedding $\theta_X\colon H^2(X,\Z)\hookrightarrow\Lambda_X$ (see~\cite[Section 9.1.2]{Markman:Torelli} and~\cite[Section 3.7.1]{Debarre:HK}). 
Let $\bv_X\in\Lambda_{X}^{1,1}$ be the primitive generator of $\theta_X(H^2(X,\Z))^\perp\subset\Lambda_X$.
By using the Holomorphic Lefschetz Fixed Point Formula, we can classify the possible invariant lattices with respect to $\varphi$ (see Proposition~\ref{prop:di questa dovevamo accorgercene}). 
We then distinguish two cases, according to whether $\varphi$ acts trivially or not on $\bv_X$.
If $\varphi$ acts trivially on $\bv_X$, we first look for invariant algebraic classes $\bw\in\Lambda_{X}^{1,1}$ such that $(\bv_X,\bw)$ is small, and either $\bw^2=-2$ or $\bw^2=0$.
If one of such classes exists, then it corresponds to a spherical or isotropic contraction on a birational model of $X$: we do study this contraction and show that the only possibility for $\varphi$ to not have fixed points is that it has order~$2$ and it comes from a construction as in Theorem~\ref{thm:Main}\ref{enum:Main2}.
The only case when such a class $\bw$ does not exist, is $n=2$.
We then need a direct argument, which has already been done in~\cite[Proposition 6.17]{BNWS:SmithTheory}.

If $\varphi$ does not act trivially on $\bv_X$, then it must act as $-1$. 
Hence, $p=2$ is the only possibility. 
We prove that such an action must have fixed points.
The approach is similar to the other case, but here we look for invariant algebraic classes $\ba\in\Lambda_{X}^{1,1}$ such that $\ba^2=-2$ and $(\bv_X,\ba)=0$.
If one of these classes exists, then it corresponds to a spherical divisorial contraction, which we can study by applying the results in~\cite{BM:Walls}; see Section~\ref{sec:Birational}.
If such a class $\ba$ does not exist, then we can again classify the possible lattices and use some geometric input to study them; see Section~\ref{sec:Proof}.

\subsection{Applications to Enriques manifolds}\label{subsec:IntroEnriques}

We can rephrase Theorem~\ref{thm:Main} in terms of the classification of Enriques manifolds. 

\begin{coro}\label{cor:Main}
Let $p\geq2$ be a prime number.
Let $Z$ be an Enriques manifold of $\mathrm{K3}^{[n]}$-type with index  $p$. 
Then $p=2$ and for a general small deformation of $Z$ the involution on its universal cover is induced by an Enriques involution.
\end{coro}

Corollary~\ref{cor:Main} classifies all Enriques manifolds of K3$^{[n]}$-type, but we cannot exclude yet the existence of cyclic covers of order $2^r$, with $r\geq2$.
These covers will always factor (at least the general member in the moduli space) through an involution induced by an Enriques involution, but we cannot rule out the existence of a further fixed-point free involution.

It is also interesting to notice that, differently from hyper-K\"ahler manifolds, the moduli space of Enriques manifolds is not connected.
This was an open question, but it does follow from our general version of Proposition~\ref{prop:OS}: see Remark~\ref{rmk:OS2}.
We do not know the number of connected components.

\subsection{Previous results and further questions}\label{subsec:IntroFurther}

By~\cite[Proposition 6.17]{BNWS:SmithTheory}, it was already known that there are no Enriques manifolds of $\mathrm{K3}^{[2]}$-type; we assume and extend this result.
The natural question is to generalize this to the other known families of hyper-K\"ahler manifolds, even in the singular case.
The case of Enriques manifolds of $\mathrm{Kum}_n$-type seems worth further study: while some of our techniques do work in this case, the geometry of birational contractions is more complicated.
Examples in this class are in~\cite{BNWS:Enriques}. 
Instead, by~\cite{BGGG:EnriquesOG10}, there are no Enriques manifolds of OG10-type: the proof uses still another approach, via the LLV algebra.
Corollary~\ref{cor:Main} can also be used, together with~\cite{FRTV}, to describe the Brauer group of Enriques manifolds of K3$^{[n]}$-type.

\subsection*{Acknowledgements}
We would like to thank Samuel Boissi\`ere, Enrico Fatighenti, Alessandro Frassineti, Franco Giovenzana, Annalisa Grossi, James Hotchkiss, Alexander Kuznetsov, Kieran O'Grady, \'Angel R\'ios Ortiz, Alessandra Sarti, and Matteo Verni for useful comments and discussions.

\subsection*{AI Disclosure}
In a dark summer night, one of the authors got discouraged by the recent release on the Navier--Stokes problem and prompted an LLM (ChatGPT 6 Astra, with a Plus subscription) to see if it could solve the problem we had been working on for the last year. 
Fortunately for our Egos, the machine was unable to solve it from scratch, without using the arguments we had already devised for the solution presented at a conference in June 2026.  
It did however point out the following reference which we no longer were aware of:
\begin{center}
``Automorphisms of Hyperk\"ahler manifolds"~\cite[Chapter 6]{Mon_PhD},
\end{center}
which lead to a simplification of the previous proof (see Proposition~\ref{prop:di questa dovevamo accorgercene}, which is the only content of the paper obtained with the help of an LLM; see also~\cite{BNWS:SmithTheory,Camere} for other applications of the same argument in the literature). 
The argument presented in this paper differs from that presented previously in June 2026 as it no longer relies on a detailed analysis of Lagrangian fibrations and on several explicit examples. 
The rest of the proof strategy is the same.
\begin{center}
    \href{https://www.youtube.com/watch?v=hQMAYZJ_4bo}{The authors take full responsibility}
\end{center}


\section{Review on lattice theory}\label{sec:Lattice}

In this section we collect a few basic results on lattice theory.
In particular, we review the classification of certain lattices which will be used in the proof of Theorem~\ref{thm:Main}.

To study fixed points of finite group actions on a hyper-K\"ahler manifold, the main approach we use is to try to realize these actions geometrically.
Then to study fixed points, we use certain birational contractions.
For instance, the existence of such contractions can be encoded in purely lattice theoretical terms such as the existence of an isotropic vector in the second cohomology group with certain properties.
To this end, we have the following two elementary remarks.
Recall that, for a lattice $(L,(-,-))$, the \emph{divisibility} of a nonzero vector $\bv\in L$ is the positive generator of the ideal $(\bv, L)\subset\Z$; it is denoted by $\div(\bv)$. 

\begin{lemm}\label{lem:double isotropic}
Let $(L,(-,-))$ be an even lattice such that we have a decomposition
\[
L=U(q_1)\oplus U(q_2)\oplus L',
\]
for $q_1,q_2\in\Z_{\geq1}$.
Let us denote $q=\mathrm{lcm}(q_1,q_2)$ and let us assume that either $q=1$, or $q\geq2$ is a prime number.
Let $\bv\in L$ be a vector.
We write it as
\[
\bv=\alpha_1(a_1\be_1+b_1\bff_1)+\alpha_2(a_2\be_2+b_2\bff_2)+\bv',
\]
where $\bv'\in L'$ and, for $i=1,2$, $\be_i,\bff_i$ denotes the hyperbolic basis of $U(q_i)$ and $\alpha_i,,a_i,b_i\in\Z$, $\gcd(a_i,b_i)=1$.
We assume that $\div(\bv)=q$ and, if $q\geq2$, that $q$ does not divide $\gcd(\alpha_1,\alpha_2)$.
Then there exists an isotropic element $\bw\in L$ such that $(\bv,\bw)\geq1$ and $(\bv,\bw)$ is either~$1$ or $q$.
\end{lemm}

\begin{proof}
By assumption we have
\[
q=\gcd(\alpha_1a_1q_1,\alpha_1b_1q_1,\alpha_2a_2q_2,\alpha_2b_2q_2,\div_{L'}(\bv')).
\]
Moreover, if $\div(\bv)=q\geq2$, we have
\[
q\nmid \gcd(\alpha_1a_1,\alpha_1b_1,\alpha_2a_2,\alpha_2b_2)=\gcd(\alpha_1,\alpha_2),
\]
and thus, up to reordering, since $q$ is prime, we can assume that $q$ does not divide $\alpha_1a_1$ and $\alpha_1a_1$ is nonzero.

We consider the even lattice $\widehat{L}=U\oplus U\oplus L'$ and the inclusion of lattices
\[
L\overset{\iota}{\longhookrightarrow}\widehat{L}
\]
induced, for $i=1,2$, by
\[
U(q_i)\longhookrightarrow U,\qquad \be_i,\bff_i\longmapsto \widehat{\be_i},q_i\widehat{\bff}_i.
\]
Notice that $q\cdot\widehat{L}\subset L$.
Then
\[
\widehat{\bv}\coloneqq\iota(\bv)=\alpha_1(a_1\widehat{\be}_1+b_1q_1\widehat{\bff}_1)+\alpha_2(a_2\widehat{\be}_2+b_2q_2\widehat{\bff}_2)+\bv'
\]
is a nonzero vector with
\[
\div(\widehat{\bv})=\gcd(\alpha_1a_1,\alpha_1b_1q_1,\alpha_2a_2,\alpha_2b_2q_2,\div_{L'}(\bv'))=1,
\]
In particular, $\widehat{\bv}$ is primitive.
By Eichler's criterion~\cite[Theorem I.2.9]{BHPV04}, there is an orthogonal transformation $\psi\in O(\widehat{L})$ such that
\[
\psi(\widehat{\bv})=\frac{\widehat{\bv}^2}{2}\widehat{\be}_1+\widehat{\bff}_1\in U\subset\widehat{L}.
\]
We let $\widehat{\bw}\coloneqq\psi^{-1}(\widehat{\be}_1)\in\widehat{L}$.
Then $\widehat{\bw}^2=0$ and $(\widehat{\bv},\widehat{\bw})=1$. 
Hence, $q\widehat{\bw}\in L$ satisfies $(q\widehat{\bw})^2=0$ and $(\bv,q\widehat{\bw})=q$; the statement follows.
\end{proof}

\begin{lemm}\label{lem:double isotropic 2}
Let $(L,(-,-))$ be an even lattice such that we have a decomposition
\[
L=U(2)\oplus U(2)\oplus L'.
\]
Let $\bv\in L$ be a primitive element with $\div(\bv)=2$.
Then there exists a primitive element $\bw\in L$ such that $(\bv,\bw)=2$ and, either $\bw^2=-2$, or $\bw^2=0$. 
\end{lemm}

\begin{proof}
First of all we will use the structure of the isometry group of $U(2)^2$. 
This is well known and elementary (see \cite[Section 3.2]{GHS} and \cite[Remark 2.4.4]{Mon_PhD}): for any $\bv\in U(2)^2$ there exists an isometry $\varphi$ such that $\varphi(\bv)$ lies in the first copy of $U(2)$. 
This implies that there is a primitive embedding $U(2)\subset \bv^\perp$.
Let us denote by $\be,\bff$ its hyperbolic basis.
Let us take now an element $\mathbf{z}\in L$ such that $(\mathbf{z},\bv)=\div(\bv)=2$ and $\mathbf{z}$ is orthogonal to $U(2)$. 
Let $a\coloneqq\frac{\mathbf{z}^2}{2}$.
We have two cases, according whether $a$ is even or odd.
If $a=2a'$, then we let
\[
\bw\coloneqq (\be-a'\bff)+\mathbf{z}.
\]
We have $(\bv,\bw)=2$ and $\bw^2=0$.

If $a=2a'-1$, then we let
\[
\bw\coloneqq (\be-a'\bff)+\mathbf{z}.
\]
We have $(\bv,\bw)=2$ and $\bw^2=-2$.
\end{proof}

The second basic property we will use about lattices is the fact that the fixed lattice is elementary: we review now this notion.
Let $n\geq1$ be an integer.
We say that an abelian group is \emph{$n$-elementary} if it has the structure of $\Z/n\Z$-module, namely if each element in the group has finite order dividing~$n$.
We say that a lattice $L$ is \emph{$n$-elementary} if its discriminant group $D(L)$ is $n$-elementary, where the \emph{discriminant group} is the finite abelian group $D(L)\coloneqq L^\vee/L$. 

\begin{lemm}\label{lem:nElem}
Let $k,l,m\geq1$.
Let $M$ be a lattice and let $L\hookrightarrow M$ be a sublattice.
If $M$ is $m$-elementary, the torsion part of $M/L$ is $l$-elementary, and $M/(L\oplus L^\perp)$ is $k$-elementary, then $L$ is $klm$-elementary.
\end{lemm}

\begin{proof}
Let $\varphi\in L^\vee$.
Since the torsion part of $M/L$ is $l$-elementary, there exists $\psi\in M^\vee$ such that $\psi |_L = l\cdot\varphi$.
Since $M$ is $m$-elementary, we can write $m\cdot\psi(-)=(\bv,-)$, for some $\bv\in M$.
Since $M/(L\oplus L^\perp)$ is $k$-elementary, we can write
\[
k\bv = \bv_L + \bv_{L^\perp},
\]
with $\bv_L\in L$ and $\bv_{L^\perp}\in L^\perp$.
Hence, for all $\bw\in L$, we have
\[
(klm)\cdot\varphi(\bw)=(k\bv,\bw)=(\bv_L+\bv_{L^\perp},\bw)=(\bv_L,\bw),
\]
and so $klm\varphi \in L$, as we wanted.
\end{proof}

We apply Lemma~\ref{lem:nElem} to the following situation.
Let $G$ be a finite group with an action by isometries on a lattice $L$.
Let us denote by $L^G$ the $G$-invariant lattice and by $L_G\coloneqq (L^G)^\perp$ the coinvariant lattice.
For all $\bv\in L$, we can write
\begin{equation*}
|G|\cdot\bv=\underbrace{\sum_{g\in G}g\bv}_{\bv^G}+\underbrace{\sum_{g\in G}\left(\bv-g\bv\right)}_{\bv_G},    
\end{equation*}
with $\bv^G\in L^G$ and $\bv_G\in L_G$.
This implies that $L^G$ and $L_G$ are sublattices, they are \emph{primitive} (i.e., the quotients $L/L^G$ and $L/L_G$ are torsion-free), $L^G=(L_G)^\perp$, and $L/(L^G\oplus L_G)$ is $|G|$-elementary.
When $L$ is furthermore \emph{unimodular} (i.e., $D(L)$ is trivial), we can then apply Lemma~\ref{lem:nElem} and deduce the following consequence.

\begin{coro}\label{cor:nElem}
Let $L$ be a unimodular lattice and let $G$ be a finite group of isometries of $L$.
Then $L^G$ and $L_G$ are $|G|$-elementary.
\end{coro}

Let us denote by
\begin{equation}\label{eq:GeneralizedK3}
\Lambda\coloneqq U^{4}\oplus E_8(-1)^{2}    
\end{equation}
the \emph{generalized $\mathrm{K3}$ lattice}.
In the proof of Theorem~\ref{thm:Main}, we will need a case by case analysis; to this end, we will need some partial classification results for primitive sublattices of $\Lambda$. 
The situation we are interested in is the following.
We have a cyclic group $G$ of prime order $p\geq2$ acting on $\Lambda$.
By Corollary~\ref{cor:nElem}, the invariant primitive sublattice $\Lambda^G$ is $p$-elementary.
Since our action will come from geometry, if $p\geq3$, we will have (by the Hodge Index Theorem) that the the signature of the lattice $\Lambda^G$ is $(2,\rk(\Lambda^G)-2)$, while if $p=2$, we have to consider two cases, according if the signature is $(2,\rk(\Lambda^G)-2)$ or $(1,\rk(\Lambda^G)-1)$.

\begin{prop}\label{prop:Classification}
Let $\Lambda$ be the generalized $\mathrm{K3}$ lattice.
Let $L\hookrightarrow\Lambda$ be a $p$-elementary primitive sublattice of rank $r$.
We assume that:
\begin{enumerate}[{\rm (a)}]
\item\label{enum:Classification1} either $p=2$, $r=11,12$, and $L$ has signature $(2,r-2)$;
\item\label{enum:Classification3} or $p=3$, $r=8$ and $L$ has signature $(2,6)$.
\end{enumerate}
Then $L$ appears in Table~\ref{tab:1}.
\end{prop}

Notice that all the lattices in the table have a primitive embedding in $\Lambda$: this follows by a simple direct computation. 
The classification above can be seen as a special case of a more general classification of actions on lattices associated to hyper-K\"ahler manifolds of \K3n, see \cite{BCS:ClassificationAutomorphisms,CaCaCa,BrCa} and references therein. 
The lattices in Table~\ref{tab:1} have several different presentations; we choose the one which will be convenient for us in the proof of Theorem~\ref{thm:Main}.

\begin{proof}
We can easily classify these lattices, by using~\cite{Nikulin:Integer} (see also~\cite{Dolgachev:Bourbaki}; we actually use~\cite[Section 1]{Cattaneo_Phd} as our main reference, since all statements we need are reported there).
By~\cite[Theorem 1.3.3]{Cattaneo_Phd}, an even $p$-elementary lattice $L$ of signature $(l_+,l_-)$ such that $l_+,l_-\geq1$ is uniquely determined by its signature and the induced quadratic form $q_L$ on $D(L)$ (see~\cite[Section 1.1]{Cattaneo_Phd}) as long as either $p=2$, or $p\geq3$ and $r\geq3$.
If $p=3$, then the quadratic form $q_L$ is uniquely determined by the signature and the number $a$ of generators of $D(L)$: if we write $D(L)\cong(\Z/p\Z)^{\times a}$, with $a\geq1$, then $q_L$ is uniquely determined by the triple $(l_+,l_-,a)$ (see~\cite[Remark 1.2.3]{Cattaneo_Phd}).
By using this and the congruence relation~\cite[Eqn.~(3)]{Cattaneo_Phd}, we immediately get the classification in the case $p=3$ and $r=8$.

If $p=2$, then the quadratic form $q_L$ is uniquely determined by the signature, the number of generators of $D(L)$, and by a further element $\delta(L)\in\Z/2Z$ (see~\cite[Definition 1.3.10]{Cattaneo_Phd}). 
By using~\cite[Theorem 1.3.11]{Cattaneo_Phd}, a quick computation gives the rest of Table~\ref{tab:1}.
\end{proof}

\begin{table}
\begin{tabular}[t]{|c|c|c||c|c|c|}
\hline
        $p$ & Rank & Lattice & $p$ & Rank & Lattice \\\hline  
        2 & 11 & $U^2\oplus E_7(-1)$ &       2 & 11 & $U^2\oplus D_6(-1)\oplus (-2)$ \\\hline
        2 & 11 & $U(2)^2\oplus E_7(-1)$ &        2 & 11 & $U^2\oplus (-2)^7$ \\\hline
        2 & 11 & $ U(2)^2\oplus D_4(-1)\oplus (-2)^3$ &        2 & 11 & $U(2)^2\oplus (-2)^7$ \\\hline

        2 & 12 & $U^2\oplus E_8(-1)$ &        2 & 12 & $U^2\oplus D_8(-1)$ \\\hline
        2 & 12 & $U^2\oplus E_7(-1)\oplus (-2)$ &        2 & 12 & $U(2)^2\oplus E_8(-1)$ \\\hline
        2 & 12 & $U^2\oplus D_6(-1)\oplus (-2)^2$ &        2 & 12 & $U(2)^2\oplus D_8(-1)$ \\\hline
        2 & 12 & $U(2)^2\oplus E_7(-1)\oplus (-2)$ &        2 & 12 & $U^2\oplus E_8(-2)^2$ \\\hline
        2 & 12 & $U^2\oplus (-2)^8$ &        2 & 12 & $U\oplus U(2)\oplus E_8(-2)$ \\\hline
        2 & 12 & $U(2)^2\oplus D_4(-1)\oplus (-2)^4$ &        2 & 12 & $U(2)^2\oplus E_8(-2)$ \\\hline
        2 & 12 & $U(2)^2\oplus (-2)^8$    &   3  & 8 & $U^2\oplus A_2(-1)^2$ \\\hline
      3  & 8 & $U\oplus U(3)\oplus A_2(-1)^2$ &      3  & 8 & $U(3)^2\oplus A_2(-1)^2$ \\\hline
\end{tabular}
\vspace{0.5cm}
\caption{Signature $(2,\rk(L)-2)$}\label{tab:1}
\label{tab:possible action p not 2}
\end{table}

\begin{prop}\label{prop:Classification2}
Let $\Lambda$ be the generalized $\mathrm{K3}$ lattice.
Let $L\hookrightarrow\Lambda$ be a $2$-elementary primitive sublattice of rank $r=10,11$ and signature $(1,r-1)$.
Then $L$ contains an isotropic vector and either a vector of square $-2$, or $L\cong U(2)\oplus E_8(-2)$.
\end{prop}

\begin{proof}
The claim about the isotropic vector holds trivially because of the assumptions on the signature and the rank.
The rest of the argument is the same as in the proof of Proposition~\ref{prop:Classification}.
The only difference is that for signature $(1,r-1)$, if the lattice contains no vectors of square $-2$, then $\delta=0$ and the rank must be equal to the number of generators of the discriminant group (see Lemma~\ref{lem:2elementary} below).
The result follows.
\end{proof}

\begin{lemm}\label{lem:2elementary}
Let $L$ be an even 2-elementary lattice of signature $(1,l_-)$, $l_-\geq 1$ containing no element of square $-2$. 
Then $\delta=0$ and $D(L)$ has length $1+l_-$.
\end{lemm}

\begin{proof}
To prove our claim, we make repeated use of~\cite[Theorem 1.4.11]{Cattaneo_Phd} and we decompose $L=L'\oplus T$, where $T$ has elements of square $-2$, by taking advantage of the existence and uniqueness statements in \emph{loc.~cit.}
First, let us obtain such a decomposition if $\delta\neq 0$. Indeed, by \emph{loc.~cit.}, there exists a lattice $L'$ of signature $(1,l_--1)$ such that $L=L'\oplus (-2)$.
Let us suppose now that $\delta=0$ and let $a$ be the length of $D(L)$. 
Let us suppose $a<1+l_-$. 
Since $a\equiv 1+l_-\pmod 2$ and $l_-\equiv 1\pmod 4$ by \emph{loc.~cit.}, there exists a lattice $L'$ of signature $(0,l_--1)$ such that $L=U\oplus L'$, unless $a=l_-$ and $l_--1$ is not divisible by $8$.
Let us prove that we can also deal with this case: indeed, we can write $L=L'\oplus D_4(-1)$: the first lattice has rank $a-2$, discriminant group generated by $a-2$ elements and satisfies $1-(l_--5)\equiv 8$, hence it exists by \emph{loc.~cit.}
Therefore our claim holds.
\end{proof}


\section{Review on hyper-K\"ahler manifolds}\label{sec:hk_enriques}

Let $X$ be a smooth complex projective hyper-K\"ahler manifold which is of \emph{$\mathrm{K3}^{[n]}$-type}, namely it is deformation equivalent to the Hilbert scheme of points on a K3 surface. 
We assume here that $n\geq2$.
Hyper-K\"ahler manifolds of $\mathrm{K3}^{[n]}$-type form a unique family of deformations. 
We refer to~\cite{Debarre:HK} as general reference.

Recall the extended Mukai lattice $\Lambda$, which was defined in~\eqref{eq:GeneralizedK3}. 
By~\cite[Corollary 9.5(1)]{Markman:Torelli}, given such $X$, there is a canonical $O(\Lambda)$-orbit $[\theta_X]$ of primitive isometric embeddings
\begin{equation}\label{eq:MarkmanEmbedding}
\theta_X\colon H^2(X,\Z) \longhookrightarrow \Lambda.    
\end{equation}
Here $H^2(X,\Z)$ is endowed with the Beauville--Bogomolov--Fujiki quadratic form $q_X$ (see~\cite[Th\'eor\`eme 5]{Beauville:c1=0}); we denote by $D(X)$ the discriminant group of $H^2(X,\Z)$.
We denote by $\bv_X$ a generator of $\theta_X(H^2(X,\Z))^\perp$; it satisfies $\bv_X^2=2n-2$.
We call the lattice $\Lambda$ the \emph{Markman--Mukai lattice} once we endow it with the weight~2 Hodge structure coming from the one of $H^2(X,\Z)$ via a fixed embedding $\theta_X$, and denote it by $\Lambda_X$. We let $\Lambda_{X}^{1,1}\subset\Lambda_X$ be the $(1,1)$-part.
Notice that $\bv_X\in\Lambda_{X}^{1,1}$.

It is a consequence of~\cite[Lemma 9.2]{Markman:Torelli} that the group of automorphisms of $X$ can be identified both with the group of isometries of $H^2(X,\Z)$ which preserve the ample cone and act as $\pm1$ on $D(X)$ (we denote this group by $\widehat{O}^+(H^2(X,\Z))$) or equivalently to the group of those isometries preserving the ample cone and which admit an extension as isometries of $\Lambda_X$, compatibly with $\theta_X$ (see also~\cite[Section 9.1]{Markman:Torelli}).
In particular, given an element $\varphi\in\widehat{O}^+(H^2(X,\Z))$, it acts as $\pm1$ both on $D(X)$ and on $\bv_X$: the relation between these two actions is summarized in the following result, whose proof is an immediate consequence of what we just discussed.

\begin{lemm}\label{lem:MukaiExtension}
Let $\varphi\in\widehat{O}^+(H^2(X,\Z))$.
\begin{enumerate}[{\rm (a)}]
    \item If $\varphi$ acts trivially on $D(X)$, then $\varphi\cdot\bv_X=\bv_X$.
    \item If $\varphi$ acts on $D(X)$ by $-1$, then $\varphi\cdot\bv_X=-\bv_X$.
\end{enumerate}
\end{lemm}

In what follows we will be interested in the action of a finite group $G\subset\Aut(X)$ of automorphisms of $X$ with prime order $p\coloneqq |G|\geq2$, generated by a (non symplectic) automorphism $\varphi$.
By the above discussion, $\varphi$ maps $\bv_X$ into itself unless $p=2$.

The following results hold for general hyper-K\"ahler manifolds.
Since we are interested in non symplectic actions, we can always suppose that everything is projective.

\begin{lemm}\label{lem:OrderForEnriques}
Let $X$ be a projective hyper-K\"ahler manifold of dimension $2n$, and let $G\subset\Aut(X)$ be a finite group of automorphisms of $X$.
Assume that all nontrivial elements of $G$ have no fixed point.
Then $G$ is cyclic and $|G|$ divides $n+1$.
\end{lemm}

\begin{proof}
This is~\cite[Proposition 2.4]{OS:Enriques1}: it follows from the fact that $\chi(X,\cO_X)=n+1$.
\end{proof}

By using Lemma~\ref{lem:OrderForEnriques}, to study free group actions on hyper-K\"ahler manifolds (and thus Enriques manifolds) we can then take a finite group $G$ and assume that its order $p\coloneqq|G|\geq2$ is a \emph{prime} number.
By fixing the lattice $L=H^2(X,\Z)$ as an abstract lattice, we can consider $G$ as a subgroup of $O(L)$.
In particular, as explained in detail in~\cite[Section 4]{BCS:ClassificationAutomorphisms} and in~\cite[Section 2]{OS:Enriques2}, it makes sense to consider deformations of the pair $(X,G)$ (or better, $(X,\varphi)$) and they have nice properties.
For instance, in this context, the following is the content of~\cite[Lemma 3.2]{PS}:

\begin{lemm}\label{lem:GeneralAction}
Let $X$ be a projective hyper-K\"ahler manifold, and let $G\subset\Aut(X)$ be a finite group of automorphisms of $X$.
Assume that $p\coloneqq|G|\geq2$ is a prime number and that all nontrivial elements of $G$ have no fixed point.
Then a very general deformation $(X',G)$ of the pair $(X,G)$ satisfies
\[
\NS(X')=H^2(X',\Z)^G.
\]
\end{lemm}

We will need to compare the action of $G$ on birational projective hyper-K\"ahler manifolds. 
In such a case, they are deformation equivalent and we can identify their second cohomology group.
By considering as before the group $G$ as a subgroup of $O(L)$, it makes sense that the same action will induce an action on both manifolds.
The key point is that, if this action is free on one side, it is also free on the other:

\begin{lemm}\label{lem:BirationalEnriques}
Let $X$ be a projective hyper-K\"ahler manifold, and let $G\subset\Aut(X)$ be a finite group of automorphisms of $X$.
Assume that $p\coloneqq|G|\geq2$ is a prime number, that all nontrivial elements of $G$ have no fixed point, and that $\NS(X)=H^2(X,\Z)^G$.
Let $X'$ be a projective hyper-K\"ahler manifold and $f\colon X\stackrel{\cong}{\dashrightarrow} X'$ a birational map.
Then $G$ acts on $X'$ in such a way that $f$ is $G$-equivariant and all nontrivial elements of $G$ have no fixed point on $X'$ as well.
\end{lemm}

\begin{proof}
The proof is similar to a more general statement on Enriques varieties contained in \cite{DOTX24}. 
The fact that $G$ acts on $X'$ by extending the action on $X$ via $f$ (namely, $f$ is $G$-equivariant) follows immediately since, by assumption, every element in $G$ preserves the ample cone of $X'$.
We only need to show that $G$ has no fixed points on $X'$ as well.

Since $G$ acts freely on $X$, the quotient $Z\coloneqq X/G$ has fundamental group exactly $G$.
Let us consider the quotient $Z'\coloneqq X'/G$.
Then $Z'$ has at worst quotient and therefore klt singularities.
Hence, by~\cite[Theorem 1.1]{Tak03}, if we choose a resolution of singularities $\widetilde{Z}'\to Z'$, we have that the fundamental group of $\widetilde{Z}'$ is the same as the fundamental group of $Z'$. 
Since the fundamental group is a birational invariant for smooth projective varieties, we deduce that the fundamental group of $Z'$ is also $G$.

Suppose, for a contradiction, that the action of $G$ on $X'$ has fixed points.
Then, since $X'$ is simply connected, the quotient $Z'$ stays simply connected.
This follows from~\cite[Theorem 4]{Armstrong:CalculatingFundamental}.
The argument is actually quite intuitive, as we can lift any path with base point a singular point of $Z'$ to a closed path on $X'$ (as over the singular point we have a single point in the preimage, because the stabilizer is forced to be maximal) hence to a homotopically trivial path, and the pushforward of the homotopy gives us the simple connectedness of $Z'$.
But this is a contradiction, whence the claim follows.

For a more elementary argument, see~\cite[Proposition A.2]{KoSza}.
\end{proof}

Finally, we have the following important reduction in the \K3n.

\begin{prop}\label{prop:di questa dovevamo accorgercene}
Let $X$ be a projective hyper-K\"ahler manifold of $\mathrm{K3}^{[n]}$-type, and let $G\subset\Aut(X)$ be a finite group of automorphisms of $X$.
Assume that $p\coloneqq|G|\geq2$ is a prime number, and that all nontrivial elements of $G$ have no fixed point.
Let $r\coloneqq\rk(H^2(X,\Z)^G)\geq1$. 
Then one of the following holds:
\begin{itemize}
    \item $p=2$ and $r=10,11$;
    \item $p=3$ and $r=7$.
\end{itemize}
\end{prop}

\begin{proof}
We apply the Holomorphic Lefschetz Fixed Point Formula (see \cite{aty,don}) to the sheaf of differentials $\Omega_X^1$. 
Since $\varphi$ has no fixed points on $X$, this can be written as
\begin{equation}\label{eq:TraceFormula}
\sum_{i=0}^{2n} (-1)^i \mathrm{tr}_{\varphi}(H^i(X,\Omega_X^1))=0.
\end{equation}

By a direct computation using~\cite{Leh} (see also the computational tools in~\cite{Kap}), the cohomology of $\Omega^1_X$ can be written in terms of $H^1(X,\Omega_X^1)$ as follows.
First of all, we have that
\[
H^{2j}(X,\Omega_X^1)=0,\quad \text{for all }j=0,\dots,n.
\]
To compute $H^{2j+1}(X,\Omega_X^1)$, let us denote by $\eta\in H^0(X,\Omega_X^2)$ the symplectic form on $X$.
We consider the operators
\[
\overline{\eta}\wedge - \colon H^{2j+1}(X,\Omega_X^1)\longrightarrow H^{2j+3}(X,\Omega_X^1),
\]
for $j=0,\dots,n-2$.
Then
\[
\overline{\eta}^{j}\wedge - \colon H^1(X,\Omega_X^1) \longhookrightarrow H^{2j+1}(X,\Omega_X^1)
\]
is injective, the primitive subspace
\[
P\coloneqq\ker\left(\overline{\eta}^{n-2}\wedge -\colon H^3(X,\Omega_X^1)\longrightarrow H^{2n-1}(X,\Omega_X^1) \right)\cong\C
\]
has dimension~1, and we have a decomposition
\[
\begin{split}
&H^{2j+1}(X,\Omega^1_X)=\left(\overline{\eta}^j\wedge H^1(X,\Omega_X^1)\right)\oplus \left(\overline{\eta}^{j-1}\wedge P\right),\quad \text{ for }j=1,\dots,n-2\\
&H^{2n-1}(X,\Omega^1_X)=\overline{\eta}^{n-1}\wedge H^1(X,\Omega_X^1).    
\end{split}
\]

We can now compute the action of $\varphi^*$, by using this decomposition.
First of all, the trace of $\varphi^*$ on $H^1(X,\Omega_X^1)$ can be computed by using the Hodge decomposition, and it is the integer
\[
k\coloneqq r-\frac{21-r}{p-1}\in\Z.
\]
Moreover, we must have $\varphi^*\overline{\eta}=\xi\overline{\eta}$, where $\xi$ is a primitive $p$-th root of~1. 
Similarly, since $P\cong\C$, the action of $\varphi^*$ on $P$ is also the multiplication by $\xi'$, where now $\xi'$ is any $p$-th root of~1.
Then, we can write~\eqref{eq:TraceFormula} as
\[
k\sum_{i=0}^{n-1}\xi^i+\xi'\sum_{i=0}^{n-3}\xi^{i}=0.
\]
By Lemma~\ref{lem:OrderForEnriques}, $n\equiv -1\pmod p$; therefore an elementary computation shows that, if $p\neq 2,3$, the second term is not proportional to the first. 
If $p=2$, then $n$ is odd and $\xi'=\pm 1$, so the equation gives $k=\pm 1$ which means $r=10$ or $r=11$. 
If $p=3$, then $n-3\equiv 2\pmod 3$, so that the equation gives $k(1+\xi)=0$, which yields $k=0$ and $r=7$.
\end{proof}


\section{Review on Bridgeland stability conditions}\label{sec:Bridgeland}

In this section we start by reviewing briefly Bridgeland stability conditions for twisted K3 surfaces (Section~\ref{subsec:BridgelandTwistedK3}).
Then we apply these techniques (in Section~\ref{subsec:EnriquesModuli}) to construct examples of Enriques manifolds.
Finally, in Section~\ref{subsec:BirationalContractions}, we review birational contractions of hyper-K\"ahler manifolds of \K3n.

\subsection{Twisted K3 surfaces}\label{subsec:BridgelandTwistedK3}

Let $S$ be a projective K3 surface and let $\beta\in\Br(S)$.
In this section we consider the bounded derived category $\Db(S,\beta)$ of $\beta$-twisted coherent sheaves on $S$.
Stability conditions on $\Db(S,\beta)$ were studied in~\cite[Section 3.1]{HMS:Generic}; this is analogous to the untwisted case, studied first in~\cite{Bridgeland:K3}.
This has been expanded and further generalized in~\cite[Part III]{HP:Index}.

For the purposes of this paper, we simply recall the basic properties (and refer to~\emph{loc.~cit.} for the details).
To $(S,\beta)$ we can associate the full cohomology of the underlying K3 surface
\[
H^*(S,\Z)=H^0(S,\Z)\oplus H^2(S,\Z)\oplus H^4(S,\Z),
\]
together with the Mukai pairing
\[
(\bv,\bv')\coloneq\int_S\left(v_1\cup v_1' - v_0v_2'-v_2v_0'\right)\in\Z,
\]
for $\bv=(v_0,v_1,v_2),\bv'=(v_0',v_1',v_2')\in H^*(S,\Z)$.
This is isometric to the extended K3 lattice $\Lambda$ of~\eqref{eq:GeneralizedK3}.
We endow this lattice with the twisted weight~2 Hodge structure coming from $(S,\beta)$ (see~\cite[Definition 2.3]{HS:Twisted}), and denote this by $\widetilde{H}(S,\beta,\Z)$; this is called the \emph{Mukai Hodge structure} associated to $(S,\beta)$.\footnote{A word of caution on the notation: to be precise, to have the Hodge structure we will need to choose a B-field lift of $\beta$, namely a class $B\in H^2(S,\Q)$ such that $e^B=\beta$. We refer to~\cite[Section 1]{HS:Caldararu} for a discussion on this: in particular, on the dependence of this structure when changing $B$ with a class in $\NS(S)_{\Q}$ or by a class in $H^2(S,\Z)$. We will see more on this in Section~\ref{subsec:EnriquesModuli}. The Mukai vector will also depend on this choice.}
By using the twisted Mukai vector (see~\cite[Definition 4.1]{HS:Twisted})
\[
v\colon K(\Db(S,\beta))\longrightarrow\widetilde{H}^{1,1}(S,\beta,\Z),
\]
we can identify the numerical Grothendieck group $K_{\mathrm{num}}(\Db(S,\beta))$ with $\widetilde{H}^{1,1}(S,\beta,\Z)$.

Bridgeland stability conditions for general categories have been defined in~\cite{Bridgeland:Stab}.
We will work here with the refined version, which includes moduli spaces, introduced in~\cite{BLMNPS:Family}: in this paper a (numerical) \emph{stability condition} is a stability condition on $\Db(S,\beta)$ over $\Spec(\C)$ with respect to $(\widetilde{H}^{1,1}(S,\beta,\Z),v)$ of~\cite[Definition 21.15]{BLMNPS:Family}.\footnote{This is often called a \emph{proper stability condition over $\C$}.}
Roughly, this is a pair $\sigma=(Z,\cP)$, where
\[
Z\colon\widetilde{H}^{1,1}(S,\beta,\Z)\longrightarrow\C
\]
is a group homomorphism and
\[
\cP = \bigcup_{\varphi\in\R} \cP(\varphi)\subset\Db(S,\beta)
\]
is the set of $\sigma$-semistable objects, parameterized by their phase $\varphi$, with the compatibility
\[
Z(v(E))=|Z(v(E))|\cdot e^{i\pi\varphi}\neq0,\qquad\text{ for all }E\in\cP(\varphi),
\]
and the key property that every object in $\Db(S,\beta)$ admits a Harder--Narasimhan filtration (namely a sequence of triangles in $\Db(S,\beta)$) in semistable objects of descending phases.
We do not need to recall the additional properties of the definition, but we mention two important consequences for us.
First of all, the Bridgeland Deformation Theorem implies that we have a space of stability conditions $\Stab(S,\beta)$ which is a complex manifold of dimension $\rk(\widetilde{H}^{1,1}(S,\beta\Z))=\rho(S)+2$ (see~\cite[Theorem 22.2]{BLMNPS:Family}).
Moreover, the universal cover $\widetilde{\GL}_2^+(\R)$ of the locus of matrices in $\GL_2(\R)$ with positive determinant acts on $\Stab(S,\beta)$, as well as the group of autoequivalences of $\Db(S,\beta)$.

Finally, for a stability condition $\sigma=(Z,\cP)\in\Stab(S,\beta)$, if we fix a vector $\bv\in\widetilde{H}^{1,1}(S,\beta,\Z)$ and a phase $\varphi\in\R$, then the moduli space $M_{(S,\beta),\sigma}(\bv,\varphi)$ parameterizing (S-equivalence classes of) $\sigma$-semistable objects in $\cP(\varphi)$ exists as a proper algebraic space over $\C$ (see~\cite[Theorem 21.24]{BLMNPS:Family}).
We will often abuse notation and write $M_{(S,\beta),\sigma}(\bv)$, without reference to the phase. The open subspace of stable objects will be denoted by $M_{(S,\beta),\sigma}^{\mathrm{st}}(\bv)$.

The space of stability conditions is \emph{nonempty} and it has a distinguished connected component, which is denoted by $\Stab^\dagger(S,\beta)$ and which can be explicitly described (see~\cite{Bridgeland:K3,HMS:Generic}).
For us, we will only need only to recall two properties.
The first one is that, given $\sigma\in\Stab^\dagger(S,\beta)$, if we deform it slightly and act with an autoequivalence of $\Aut(\Db(S,\beta))$ (preserving $\Stab^\dagger(S,\beta)$), we obtain a stability condition $\sigma_0=(Z_0,\cP_0)$ in which all skyscraper sheaves are stable (of the same phase).
Then, up to acting by $\widetilde{\GL}_2^+(\R)$ we can assume that $Z_0$ is of the form $(e^{B+B_0+\mathtt{i}\omega_0},-)$, for $\omega_0\in\Amp(S)$ and $B_0\in\mathrm{NS}(S)_\R$, where $B$ denotes a B-field lift of $\beta$ (see~\cite[Lemma 3.4]{HMS:Generic}). 

The second fundamental result is the following.
We use~\cite[Section 2.4]{BMS:SurveyFC} as our main reference for the precise statements in the untwisted case.
The statements in the twisted case are analogous or can be reduced to the untwisted version, by deformation theory (see~\cite{HS:Twisted,Yos:Twisted,HP:Index}).
Let us fix a vector $\bv=m\bv_0\in\widetilde{H}(S,\beta,\Z)$, with $m\geq1$ and $\bv_0$ primitive.
It is a result by Mukai, Kuleshov, O'Grady, and Yoshioka (see, e.g.,~\cite[Theorem 2.11]{BMS:SurveyFC}) that, for all $\sigma\in\Stab^\dagger(S,\beta)$, the moduli space $M_{(S,\beta),\sigma}(\bv)$ is nonempty if $\bv_0^2\geq-2$.
In such a case, we have three cases to consider.

If $m=1$, by work of Beauville, Mukai, Huybrechts, O’Grady, and Yoshioka (see, e.g.,~\cite[Theorem 2.12]{BMS:SurveyFC}), we have the following.
If $\sigma$ is a $\bv$-generic stability condition, then $M\coloneqq M_{(S,\beta),\sigma}(\bv)=M_{(S,\beta),\sigma}^{\mathrm{st}}(\bv)$ is a smooth projective hyper-K\"ahler manifold of \K3n, where $n=\frac{\bv^2+2}{2}$.
Moreover, we have an isomorphism (induced by the Mukai morphism; for the definition, valid also for stability conditions and in the twisted case, see, e.g.,~\cite[(1.6)]{Yos:Abelian}):
\begin{equation}\label{eq:MukaiIsom}
\theta_M\colon H^2(M,\Z)\xlongrightarrow{\cong}\begin{cases}
    \bv^\perp,&\text{ if }\bv^2\geq2\\
    \bv^\perp/\bv,&\text{ if }\bv^2=0,
\end{cases}    
\end{equation}
which is an isometry with respect to the Mukai pairing on the RHS and the Beauville--Bogomolov--Fujiki form on the LHS.
Finally, when $\bv^2\geq2$, the Mukai isomorphism~\eqref{eq:MukaiIsom} is compatible with~\eqref{eq:MarkmanEmbedding}.
In fact, the Markman--Mukai lattice $\Lambda_M$ coincides with $\widetilde{H}(S,\beta,\Z)$, the embeddings $\theta_M$ are in the same orbit, and $\bv=\bv_M$.

The case $m=2$ and $\bv_0^2=2$ is the celebrated example by O'Grady: if $\sigma$ is a $\bv$-generic stability condition, then $M\coloneqq M_{(S,\beta),\sigma}(\bv)$ admits a resolution of singularities $\widetilde{M}\to M$ which is a smooth hyper-K\"ahler manifold of dimension~10.
For us, we will be interested only in the singular moduli space $M$.
Hence, we will treat O'Grady example, with the previous smooth cases and all the other singular cases all together.
We then use the following general notation: given $\bv=m\bv_0$, we set $k\coloneqq\frac{\bv_0^2}{2}$.
The general result, due to Yoshioka, Kaledin--Lehn--Sorger, and Perego--Rapagnetta is then~\cite[Theorems 1.7 \& 1.10]{PR:ModuliSpaces} (see also~\cite[Theorem 2.14]{BMS:SurveyFC} and references therein for the case of Bridgeland stability conditions): for $m,k\in\Z_{\geq1}$ and $\sigma$ a $\bv$-generic stability condition, the moduli spaces $M\coloneqq M_{(S,\beta),\sigma}(\bv)$ are all locally trivially deformation equivalent. Moreover, they are irreducible symplectic varieties of dimension~$2m^2k+2$, which are $\Q$-factorial and with simply connected regular locus.
Finally, they have at worst terminal singularities if $(m,k)\neq(2,1)$ (namely, except in the O'Grady example, where they have canonical singularities); they are smooth if $m=1$.
The Mukai morphism~\eqref{eq:MukaiIsom} is also always an isomorphism, for any $(m,k)$.
A locally trivial deformation of $M$ will be called an irreducible symplectic variety of $\mathrm{PR}_{m,k}$-type.
Of course, if $m=1$, then being of $\mathrm{PR}_{1,k}$-type is the same thing as being of K3$^{[k+1]}$-type.

We will also have to deal with the case $k=0$ (see, e.g.,~\cite[Lemma 7.2]{BM:Projectivity}).
Let us assume that $\sigma$ is a $\bv$-generic stability condition.
If $m=1$, then $M$ is a K3 surface, as we discussed before.
If $m\geq2$, then $M\cong\Sym^m(M_0)$ is isomorphic to the symmetric product of the K3 surface $M_0\coloneqq M_{(S,\beta),\sigma}(\bv_0)$.

In the following it will be useful to understand when a manifold of \K3n is actually a moduli space of twisted sheaves. For this, we include the following lemma which is contained in~\cite{Huy17} and is well known to experts; we prove it here for completeness.

\begin{lemm}\label{lem:UmModuliSpace}
Let $X$ be a complex projective hyper-K\"ahler manifold of $\mathrm{K3}^{[n]}$-type, $n\geq2$.
Let us assume that there is a non-zero primitive vector $\bw\in\theta_X(\NS(X))$ with $\bw^2=0$.
Then there exists a twisted $\mathrm{K3}$ surface $(S,\beta)$ and a stability condition $\sigma\in\Stab^\dagger(S,\beta)$ such that $X\cong M_{(S,\beta),\sigma}(\bv)$, with $\bv=(0,C,s)\in \widetilde{H}^{1,1}(S,\beta,\Z)$ a primitive vector, $C\in\NS(S)$ the class of a big and nef curve, $s\neq0$, and $\bw=(0,0,-1)$.
\end{lemm}

\begin{proof}
By assumption, $\bw\in\Lambda_{X}^{1,1}$, and therefore there exists $m\geq1$ such that $U(m)$ embeds (maybe non primitively) inside $\Lambda_{X}^{1,1}$.
It follows by~\cite[Lemma 2.6(ii)]{Huy17} that there exist a twisted K3 surface $(S',\beta')$ and a Hodge isometry
\[
f\colon\Lambda_X\longrightarrow H^*(S',\beta',\Z).
\]
We let $\bv_{M'}\coloneqq f(\bv_X)\in \widetilde{H}^{1,1}(S',\beta',\Z)$.

If we consider a $\bv_{M'}$-generic stability condition $\sigma'\in\Stab^\dagger(S',\beta')$, the moduli space $M'\coloneqq M_{(S',\beta'),\sigma'}(\bv_{M'})$ has the property that
\[
\Lambda_{M'}=\widetilde{H}(S',\beta',\Z)
\]
and $\theta_{M'}$ is nothing but the Mukai isomorphism of~\eqref{eq:MarkmanEmbedding}.
Hence, $f$ induces a Hodge isometry $H^2(X,\Z)\xrightarrow{\cong}H^2(M',\Z)$ such that $\theta_X=\theta_{M'}\circ f$.
By~\cite[Corollary 9.9(1)]{Markman:Torelli}, we deduce that $X$ is birational to $M'$.

By~\cite[Section 11]{BM:Walls}, we can use the vector $\bw$ to replace the twisted K3 surface $(S',\beta')$ with another twisted K3 surface $(S,\beta)$ such that the corresponding Mukai vector $\bv_{M}$ has rank~0 (see~\cite[Lemma 11.1]{BM:Walls}).
Moreover, by~\cite[Lemma 11.2]{BM:Walls}\footnote{Notice that there is an error in the statement in \emph{loc.~cit.}: the correct statement is what we are using, with $C$ big and nef, and not necessarily ample.}, we can further assume that $\bv_{M}=(0,C,s)\in \widetilde{H}^{1,1}(S,\beta,\Z)$ with $C\in\NS(S)$ the class of a big and nef curve and $s\neq0$.
Finally, by~\cite[Theorem 1.2(c)]{BM:Walls}, we deduce that there is a stability condition $\sigma\in\Stab^\dagger(S,\beta)$ such that $X$ is isomorphic to $M_{(S,\beta),\sigma}(\bv)$, as we wanted.
\end{proof}

\begin{rema}\label{rmk:UmLagrangian}
By refining Lemma~\ref{lem:UmModuliSpace} (and using \cite[Lemma 11.3]{BM:Walls}), we can also deduce that $X$ is birational to a moduli space $M_{(S,\beta),H}(\bv)$ of stable torsion twisted sheaves on $(S,\beta)$, for $H$ a $\bv$-generic ample polarization on $S$. 
The class $\bw$ will then correspond via $\theta_{\bv}$ to the nef divisor on $M_{(S,\beta),H}(\bv)$ inducing the Lagrangian fibration by Jacobians of curves in the linear system $|C|$.
\end{rema}

\subsection{Enriques manifolds and moduli spaces}\label{subsec:EnriquesModuli}

In this section we present examples of Enriques manifolds coming from moduli spaces. 
The main result is an extension of~\cite[Proposition 5.2]{OS:Enriques1} to the twisted case: incidentally, this will also answer negatively~\cite[Question 3.7]{OS:Enriques2}, by providing examples of different deformation families of Enriques manifolds of \K3n.

To state and prove our claim, we need some notation and a quick review of Brauer groups of Enriques surfaces (see~\cite{Beau:Enriques}).
Let $S$ be a K3 surface and let $\iota\in\Aut(S)$ be an automorphism on $S$.
Then $\iota$ induces an automorphisms $\iota^*$ on $\Br(S)$; moreover, for a Brauer class $\beta\in\Br(S)$ such that $\iota^*\beta=\beta$, we have an autoequivalence $\iota^*\in\Aut(\Db(S,\beta))$, which preserves the connected component $\Stab^\dagger(S,\beta)$ (since it preserves skyscraper sheaves).
To understand this autoequivalence, we will use its action on the Mukai lattice.
Hence, we fix a B-field lift $B\in H^2(S,\Q)$ such that $e^B=\beta$.
If we can choose $B$ such that $\iota^*B=B$, then the action of $\iota^*$ on $\widetilde{H}(S,\beta,\Z)$ is just the one induced by $\iota^*$.
Otherwise (which is indeed our case), we need to be more careful.

We assume then that $\iota$ is an involution on $S$, without fixed points; we denote by $T\coloneqq S/G$ the associated Enriques surface and $\varpi\colon S\to T$ the projection, where $G\coloneqq\{\Id_S,\iota\}\subset\Aut(S)$.
Let us denote by $E_{10}$ the lattice\footnote{Notice that the standard notation for this lattice should be $E_{10}(-1)$, but we will suppress the sign to shorten notation.}
\[
E_{10}\coloneqq H^2(T,\Z)_{\mathrm{tf}} \cong U\oplus E_8(-1).
\]
Then, we can identify
\begin{equation}\label{eq:DecompositionEnriques}
H^2(S,\Z) \cong E_{10}\oplus E_{10}\oplus U,    
\end{equation}
and the pull-back $\varpi^*\colon H^2(T,\Z)_{\mathrm{tf}}\to H^2(S,\Z)$ with the inclusion
\[
E_{10} \longrightarrow E_{10}\oplus E_{10}\oplus U,\qquad e\longmapsto(e,e,0).
\]
The involution $\iota^*$ acts on $H^2(S,\Z)$ as
\begin{equation}\label{eq:InvolutionEnriques}
\iota^*\colon E_{10}\oplus E_{10}\oplus U \longrightarrow E_{10}\oplus E_{10}\oplus U,\qquad (e_1,e_2,h)\longmapsto(e_2,e_1,-h).    
\end{equation}
We then have
\begin{equation}\label{eq:ExplicitInvariantLattice}
\varpi^*H^2(T,\Z)_{\mathrm{tf}}=H^2(S,\Z)^G \cong E_{10}(2),\qquad H^2(S,\Z)_G \cong E_{10}(2)\oplus U.    
\end{equation}

For a B-field $B\in H^2(S,\Z)$ as before, the condition $\iota^*\beta=\beta$ translates to the fact that $B=\frac{B_0}{2}$, with $B_0\in H^2(S,\Z)$.
We consider the autoequivalence $\iota^*\in\Aut(\Db(S,\beta))$.

\begin{lemm}\label{lem:InvolutionDb}
We write $B_0=(e_1,e_2,h)\in H^2(S,\Z)$.
Then $(\iota^*)^2=\otimes\cL$ in $\Aut(\Db(S,\beta))$, where $\cL$ is the invertible sheaf on $S$ with
\[
c_1(\cL)=(e_2-e_1,e_2-e_1,0)\in H^2(S,\Z)^G\subset\Pic(S).
\]
In particular, we have that $\iota^*$ has order~2 in $\Aut(\Db(S,\beta))$ if and only if $B_0=(e,e,h)$.
\end{lemm}

\begin{proof}
This is a simple computation in the Mukai lattice.
Indeed, by~\eqref{eq:InvolutionEnriques}, we have that
\[
i^*B=\frac12 (e_2,e_1,-h)=B + \frac12 (e_2-e_1,e_2-e_1,0) + (0,e_1-e_2,-h),
\]
and $(e_2-e_1,e_2-e_1,0)\in \varpi^*H^2(T,\Z)_{\mathrm{tf}}=H^2(S,\Z)^G\subset\Pic(S)$.
Modifying $B$ by something in $\Pic(S)_\Q$ does not change the Mukai Hodge structure.
Hence, the term $\frac12 (e_2-e_1,e_2-e_1,0)$ can be ignored.
For the modification of $B$ by $B'\in H^2(S,\Z)$ (in our case, $B'=(0,e_1-e_2,-h)$), we need to compose the isometry with the multiplication by $e^{B'}$.
This computes how $\iota^*$ acts on $\widetilde{H}(S,B,\Z)$, and so $(\iota^*)^2$.
Since $(\iota^*)^2$ maps skyscraper sheaves to themselves, the action on cohomology determines uniquely the autoequivalence, thus proving the statement.
\end{proof}

If we identify $\Br(S)$ with $\Hom_\Z(T_S,\Q/\Z)\cong(\Q/\Z)^{22-\rho(S)}$, where $T_S$ denotes the transcendental lattice, then the subgroup of Brauer classes $\beta\in\Br(S)$ such that $\iota^*\beta=\beta$ can be identified with $\Br(S)[2]\cong(\Z/2\Z)^{22-\rho(S)}$ (the action of $\iota^*$ on $T_S$ is by $-1$).
By using the exact sequence
\[
0\longrightarrow\Pic(S)\otimes\Z/2\Z\longrightarrow H^2(S,\Z/2\Z)\longrightarrow\Br(S)[2]\longrightarrow0,
\]
the subgroup $\Br(S,\iota)\subset\Br(S)[2]$ of those Brauer classes for which $\iota^*$ is an involution on $\Db(S,\beta)$ can then be identified with the image of the kernel $\ker(\varsigma)$, where
\[
\varsigma\colon H^2(S,\Z/2\Z) = E/2E \oplus E/2E \oplus U/2U \longrightarrow E/2E,\qquad \left(\overline{e}_1, \overline{e}_2,\overline{h}\right)\longmapsto \overline{e}_2-\overline{e}_1.
\]

\begin{prop}\label{prop:OS}
Let $S$ be a $\mathrm{K3}$ surface.
Assume that there exists an involution $\iota\in\Aut(S)$ such that $\iota$ has no fixed points on $S$ and let $T$ denote the associated Enriques surface and $\varpi\,:S\to T$ the quotient map.
Let $\beta\in\Br(S,\iota)$.
Let $\bv\in\widetilde{H}^{1,1}(S,\beta,\Z)$ be a primitive Mukai vector such that $\bv^2\geq0$ and $\iota^*\bv=\bv$.
Let us also assume that there exists a $\bv$-generic stability condition $\sigma\in\Stab^\dagger(S,\beta)$ such that $\iota^*\sigma=\sigma$.
Then $\iota^*$ induces an involution $\iota_\bv$ on $M_{(S,\beta),\sigma}(\bv)$.
Moreover, $E\in M_{(S,\beta),\sigma}(\bv)$ is a fixed point of $i_\bv$ if and only if there exist a Brauer class $\beta_T\in\Br(T)$ and an object $E_T\in\Db(T,\beta_T)$ such that $E\cong\varpi^*E_T$ and $\beta=\varpi^*\beta_T$.
\end{prop}

We will say that an Enriques manifold of \K3n is \emph{induced by an Enriques involution} if it arises as quotient $M_{(S,\beta),\sigma}(\bv)/\iota_\bv$ as in Proposition~\ref{prop:OS}, with $\iota_\bv$ fixed point free, for some data $(S,\iota,\beta,\bv,\sigma)$.
Similarly, we say that a pair $(X,\varphi)$, where $X$ is a compact hyper-K\"ahler manifold and $\varphi\in\Aut(X)$ an automorphism of $X$, is \emph{induced by an Enriques involution} if $(X,\varphi)\cong(M_{(S,\beta),\sigma}(\bv),\iota_\bv)$ arises from Proposition~\ref{prop:OS}, where $\varphi$ is fixed point free.
By~\cite[Proposition 3.3]{OS:Enriques2}\footnote{Actually, in \emph{loc.~cit.}, only the untwisted case is proved. The argument in the twisted case is analogous.}, any small deformation of an Enriques manifold induced by an Enriques involution is again induced by an Enriques involution; namely, the family of Enriques manifolds induced by an Enriques involution is locally complete of dimension 10.

\begin{proof}
This is a simple generalization of the proof of~\cite[Proposition 5.2]{OS:Enriques1}. 
First of all, since $\beta\in\Br(S,\iota)$, we have that $\iota^*\in\Aut(\Db(S,\beta))$ has order~2.
Since $\iota^*\bv=\bv$ and $\iota^*\sigma=\sigma$, we have that $\iota^*$ induces an isomorphism
\[
\iota_\bv\colon M_{(S,\beta),\sigma}(\bv) \xlongrightarrow{\cong} M_{(S,\beta),\iota^*\sigma}(\iota^*\bv)=M_{(S,\beta),\sigma}(\bv),
\]
which is then an involution.
Since $\sigma$ is $\bv$-generic and $\bv$ is primitive, we have that $M_{(S,\beta),\sigma}(\bv)=M_{(S,\beta),\sigma}^{\mathrm{st}}(\bv)$ consists only of stable objects; in particular, they are all simple.

Let $E\in M_{(S,\beta),\sigma}(\bv)$.
Clearly, if $E\cong\varpi^*E_T$, then $\iota^*E\cong E$, hence $E$ is a fixed point of the involution $\iota_\bv$.
Conversely, if $E$ is a fixed point, then $E$ is $\iota^*$-invariant.
We want to apply~\cite[Corollary 4.10]{BO:Equivariant}.
To this end, we notice that stability conditions in $\Stab^\dagger(S,\beta)$ which are invariant under $\iota^*$ do intersect the open subset where skyscraper sheaves are all stable (by choosing an ample class, which is invariant).
This shows that we can deform $\sigma$ in such a way that it is still $\iota^*$-invariant and, up to the action of the autoequivalence group and of $\widetilde{\mathrm{GL}}_2^+(\R)$, it is constructed by tilting of $\coh(S,\beta)$ with respect to slope-stability.
This immediately implies that the corresponding torsion pair in $\coh(S,\beta)$ is \emph{cotilting} (in the sense of~\cite[Section 5.4]{BvdB}); this implies that the heart of the stability condition has the property that its derived category is derived equivalent to $\Db(S,\beta)$ (see, e.g.,~\cite[Theorem 5.4.3 \& Remark 5.4.4]{BvdB}).
Hence, the assumptions of~\cite[Corollary 4.10]{BO:Equivariant} are met, and the subgroup $\Z/2\Z\cong\langle \iota^*\rangle\subset\Aut(\Db(S,\beta))$ comes from an action of $\Z/2\Z$ on $\Db(S,\beta)$ (in the sense of, e.g.,~\cite[Definition 2.1]{BO:Equivariant}).
This shows that both $\beta$ and $E$ descends to $T$, as we wanted.
\end{proof}

Proposition~\ref{prop:OS} applies in particularly when $\rho(S)=10$.
In such a case, the two conditions $\iota^*\bv=\bv$ and $\iota^*\sigma=\sigma$, for a $\bv$-generic stability condition on $\Db(S,\beta)$, are automatically satisfied.
Moreover, $\Br(S,\iota)=U/2U=\{1,\be,\bff,\be+\bff\}$, where $\be,\bff$ form the hyperbolic basis of $U$, and $\varpi^*\Br(T)=\{0,\be+\bff\}$, by~\cite[Proposition 5.3]{Beau:Enriques}.
If we choose $\beta\in\Br(S,\iota)\setminus\varpi^*\Br(T)$, then for any primitive Mukai vector $\bv$, $M_{(S,\beta),\sigma}(\bv)/\iota_{\bv}$ gives an example of Enriques manifold of \K3n: indeed, if the involution $\iota_\bv$ had a fixed point $E\in M_{(S,\beta),\sigma}(\bv)$, then this must be a pull-back from $T$.
In particular, $\beta=\varpi^*\beta_T$, which is not possible.

\begin{rema}\label{rmk:OS2}
The previous example does answer a version of~\cite[Question 3.7]{OS:Enriques2} negatively.
In fact, it provides a locally complete family of Enriques surface, whose very general element has universal cover which is not birational to a Hilbert scheme of points on a K3 surface.
Indeed, this can be seen in several ways: the easiest is by using the Mukai Hodge structure.
To be precise, we choose the B-field $B=\frac{B_0}{2}$, where $B_0\in U$ in the decomposition~\eqref{eq:DecompositionEnriques} is such that $B_0^2=0$.
Then, since $\rho(S)=10$, we have the following:
\[
\widetilde{H}^{1,1}(S,B,\Z)=\langle\Pic(S),(2,B_0,0),(0,0,1)\rangle,
\]
with $B_0.D=0$, for all $D\in\Pic(S)=H^2(S,\Z)^G$.
Let us choose a primitive Mukai vector $\bv=(2r,D+rB_0,s)$ with $\bv^2>0$, and $\sigma\in\Stab^\dagger(S,\beta)$ a $\bv$-generic stability condition. 
We consider the moduli space $M\coloneqq M_{(S,\beta),\sigma}(\bv)$ with the involution $\iota_\bv$.
Then, by~\cite[Corollary 1.3]{BM:Walls}, $M$ is birational to a Hilbert scheme of points on a K3 surface if and only if there exists a vector $\bw\in\widetilde{H}^{1,1}(S,B,\Z)$ such that $\bw^2=0$ and $(\bv,\bw)=1$.
This is not possible since, by using~\eqref{eq:ExplicitInvariantLattice}, the intersection between two vectors in $\widetilde{H}^{1,1}(S,B,\Z)$ is always even.
\end{rema}

\begin{rema}\label{rmk:Numerical}
We can also give a completely numerical criterion in Proposition~\ref{prop:OS}, thus proving the converse direction in~\cite[Proposition 5.2]{OS:Enriques1}.
Let us assume that $\rho(S)=10$ and $\beta=0$.
Then, as an immediate consequence of~\cite[Theorem 3.8(1)]{NY:MMP} (which is based on~\cite{Nuer:Enriques,Yos:Enriques1,Yos:Enriques2}), we deduce that there exists an object $E_T\in\Db(T)$ such that $\varpi^*E_T\in M_{S,\sigma}(\bv)$ if and only if $\bv=(r,C,s)$ with $r+s$ even.
Hence, $M_{S,\sigma}(\bv)$ gives an example of Enriques manifold if and only if $r+s$ is odd.
\end{rema}

\subsection{Birational contractions}\label{subsec:BirationalContractions}

To prove Theorem~\ref{thm:Main}, we need a good geometric description of contractions for varieties of \K3n.
The general situation can be quite intricate: we conclude the section by reviewing two special cases.

\begin{lemm}\label{lem:DivisorialContractions}
Let $X$ be a manifold of $\mathrm{K3}^{[n]}$-type and let $f\colon X\to\overline{X}$ be a divisorial contraction. 
Let $\overline{Y}\subset\overline{X}$ be an irreducible component of the singular locus of $\overline{X}$ of codimension~2.
Then there exists a proper birational morphism $Y\to\overline{Y}$ such that $Y$ is isomorphic to:
\begin{itemize}[align=left]
    \item[(Brill--Noether)] a hyper-K\"ahler manifold of $\mathrm{K3}^{[n-1]}$-type, with $n\geq2$, or an irreducible symplectic variety of $\PR_{2,k}$-type, with $k=\frac{n-2}{4}$ and $n\geq6$;
    \item[(Hilbert--Chow)] the product of a $\mathrm{K3}$ surface and a hyper-K\"ahler manifold of $\mathrm{K3}^{[n-2]}$-type, with $n\geq3$;
    \item[(Li--Gieseker--Uhlenbeck)] the product of a $\mathrm{K3}$ surface and, either a hyper-K\"ahler manifold of $\mathrm{K3}^{[n-2]}$-type, with $n\geq3$, or a variety of $\PR_{2,k}$-type with $k=\frac{n-3}{4}$, with $n\geq7$.
\end{itemize}
\end{lemm}

\begin{proof}
This is the content of the proof of~\cite[Theorem 5.7 and Section 8]{BM:Walls} in the context of moduli spaces of (twisted) stable sheaves on K3 surfaces (then extended to the general case in~\cite{BHT:Mori}), we recall it briefly here. 
See also~\cite[Section 10]{MarkPrime} for a more elementary proof with explicit geometric examples. 

A divisorial contraction is associated to a (primitive) algebraic class $\bw$ in the Markman--Mukai lattice $\Lambda_{X}^{1,1}$ such that one of the following holds:
\begin{itemize}[align=left]
    \item[(BN)] $\bw^2=-2$ and $(\bw,\bv_X)=0$,
    \item[(HC)] $\bw^2=0$ and $(\bw,\bv_X)=1$,
    \item[(LGU)] $\bw^2=0$ and $(\bw,\bv_X)=2$.
\end{itemize}
Without loss of generality, as our statement is deformation invariant, we can take a deformation of $X$ which is an actual moduli space of stable objects $M_{S,\sigma}(\bv)$ on a K3 surface $S$. 
Here we can apply \cite[Theorem 5.7 and Section 8]{BM:Walls} to obtain that the image of the contracted divisor is birational to the product $M_{S,\sigma}(\bw)\times M_{S,\sigma}(\bv-\bw)$ for some stability condition $\sigma$. 
Notice that \emph{loc.~cit.} also describes the general fiber of the contraction as a $\mathbb{P}^1$. 

Let us start with the BN contractions: in this case $M_{S,\sigma}(\bw)$ is a point. 
As $(\bv-\bw,\bw)=2$, $\bv-\bw$ can either be primitive or divisible by two. 
In the first case $M_{S,\sigma}(\bv-\bw)$ is birational to $M_{S,\sigma'}(\bv-\bw)$, for $\sigma'\in\Stab^\dagger(S)$ $(\bv-\bw)$-generic, hence a hyper-K\"ahler manifold of $K3^{[n-1]}$-type. In the second case it is birational to an irreducible symplectic variety of $\PR_{2,k}$-type, with $k=\frac{n-2}{4}$, as it has dimension $2n-2=8k+2$.
The case $k=0$ is allowed, but as we observed in Section~\ref{subsec:BridgelandTwistedK3}, in this case we get a variety birational to the symmetric square of a K3 surface, and thus again birational to the Hilbert square.

The statement is clear in the case of HC contractions, by using the explicit geometry of the Hilbert scheme.
For LGU contractions the first factor is a K3 surface, while $\bv-\bw$ can again be either primitive or divisible by two. 
In the first case we obtain the same answer of the HC case, while in the second we have a variety of $\PR_{2,k}$-type, with $k=\frac{n-3}{4}$ as $2n-4=8k+2$ (again, the case $k=0$ is allowed, and as above it is birational to the Hilbert square).
\end{proof}

Following \cite{BM:Walls}, we define a relative Picard rank one contraction to be an \emph{isotropic contraction} (resp., \emph{spherical contraction}) if, after deforming the manifold to a moduli space of stable objects on a K3 surface while preserving the contraction, one of the Mukai vectors appearing in the decompositions of strictly semistable objects is isotropic (resp., spherical). 
Hilbert--Chow and Li--Gieseker--Uhlenbeck divisorial contractions are special instances of isotropic contractions, which are divisorial, while Brill--Noether divisorial contractions are spherical.

\begin{lemm}\label{lem:UhlenbeckContraction}
Let $X$ be a hyper-K\"ahler manifold of $\mathrm{K3}^{[n]}$-type and let $X\to\overline{X}$ be an isotropic (resp., spherical) contraction. 
Then there exists a stratum $\overline{Y}\subset\overline{X}$ of the singularity stratification of $\overline{X}$ and a proper birational morphism $Y\to\overline{Y}$ such that $Y$ is the product of a $\mathrm{K3}$ surface (resp., a point) and a variety which is either of $\mathrm{K3}^{[k]}$-type, or of $\PR_{m,k}$-type, $k\geq0$.
\end{lemm}

\begin{proof}
We prove the result for isotropic contractions; the spherical case is analogous.
As before, we take a deformation of $X$ to a moduli space $M_{S,\sigma}(\bv)$ on some K3 surface $S$. 
By assumption, Mukai vectors of the decomposition of strictly semistable sheaves on $M_{S,\sigma}(\bv)$ are contained in a rank two lattice $L\subset\widetilde{H}^{1,1}(S,\Z)$, which also contains an isotropic class $\bw$. 
Without loss of generality, we can assume that $\bw$ is primitive and, by~\cite[Lemma 8.1]{BM:Walls}, all objects with Mukai vector $\bw$ are $\sigma$ stable. 
One of the strata of the contracted locus has then the space $M_{S,\sigma}(\bw)\times M_{S,\sigma}(\bv-\bw)$ as a partial resolution of singularities. 
By construction, the first space is a K3 surface, while the other is a $\PR_{m,k}$ variety.
\end{proof}


\section{Birational contractions and fixed points}\label{sec:Birational}

The goal of this section is to study the fixed points of a group $G$ of prime order in the presence of birational contractions.
A fundamental ingredient in our proof is that to such a contraction one can associate a hyper-K\"ahler manifold of lower dimension with the same group action, thus having a sort of induction on the dimension. 

We start with $G$-equivariant divisorial contractions.
Notice that, the exceptional divisor of this contraction is ruled hence rigid, therefore if the contraction is of relative Picard rank one, it suffices to assume that the class of the exceptional divisor is $G$-invariant.

\begin{prop}\label{prop:contraction}
Let $X$ be a hyper-K\"ahler manifold of $\mathrm{K3}^{[n]}$-type, and let $G$ be a group of automorphism of prime order $p\geq2$. 
Suppose that $X$ has a $G$-invariant divisorial contraction $\pi\colon X\to\overline{X}$.
Then $\Fix_G(X)$ is nonempty if $\pi$ is a contraction of type
\begin{itemize}
    \item either Brill--Noether, with $p\neq 5$;
    \item or Hilbert--Chow, with $p\geq 3$; 
    \item or Li--Gieseker--Uhlenbeck, with $p\geq 3$.
\end{itemize}
\end{prop}

\begin{proof}
Let $\varphi$ be a generator of $G$. 
Since we want to prove that $\varphi$ has a fixed point, we can suppose $p|(n+1)$, otherwise we have fixed points by Lemma~\ref{lem:OrderForEnriques}.
Let $E$ be the exceptional divisor of $\pi$. 
Up to deforming $(X,E)$, by Lemma~\ref{lem:GeneralAction}, we can suppose that $\varphi$ fixes $NS(X)$ and the contraction $\pi$ is of relative Picard rank one. 
Let $\overline{Y}\coloneqq\pi(E)\subset \overline{X}$ be the image of $E$ in $\overline{X}$. 
By Lemma~\ref{lem:DivisorialContractions}, we know that $\overline{Y}$ is irreducible and there is a variety $Y$ and a birational morphism $Y\to \overline{Y}$ such that $Y$ is one of the following:
\begin{itemize}[align=left]
    \item[(BN)] a hyper-K\"ahler manifold of K3$^{[n-1]}$-type or a variety of $\PR_{2,k}$-type, with $k=\frac{n-2}{4}$;
    \item[(HC)] the product of a K3 surface $Y_1$ and a hyper-K\"ahler manifold $Y_2$ of K3$^{[n-2]}$-type,
    \item[(LGU)] the product of a K3 surface $Y_1$ and a variety $Y_2$ which is either a hyper-K\"ahler manifold of K3$^{[n-2]}$-type or a variety of $\PR_{2,k}$-type, with $k=\frac{n-3}{4}$. 
\end{itemize}
Notice that, by our assumptions, the action of $G$ extends to $\overline{Y}$ and to a componentwise action on the factors of $Y$\footnote{In case $Y$ is a product, to ensure a componentwise action of $G$ we would need to assume that $\varphi$ acts trivially on $D(X)$. However, a non trivial action on $D(X)$ is only possible for $p=2$, and for this order we only consider contractions where $Y$ is not a product.}.
    
We claim that the $G$-action has always fixed points on $Y$.
When $Y$ is not a product and it is smooth, it is $2n-2$ dimensional, hence an order $p$ action on $Y$ has fixed point ($p$ does not divide $n$). 
If it is not a product but a variety of $\PR_{2,k}$-type, we have inside of it a manifold of K3$^{[k+1]}$-type as a component of its stratification of the singular locus, which inherits the $G$-action. 
As we have $k=\frac{n-2}{4}$ (which in particular implies that $n$ is even and $p$ cannot be $2$) and $p$ divides $k+2$ and $n+1$, it follows that $p$ must divide $4k+8$ and $4k+3$, hence we have a fixed point unless $p=5$.  

Suppose now that $Y=Y_1\times Y_2$, so in particular we assume $p\neq 2$. 
Therefore, $G$ has fixed points on $Y_1$ and, if $Y_2$ is smooth, it has dimension $2n-4$ hence $p$ does not divide $n-1$, which implies that we have fixed points on $Y_2$. 
If on the other hand $Y_2$ is a $\PR_{2,k}$ variety, it contains a manifold of K3$^{[k+1]}$-type inside its singular locus, which inherits the $G$-action.  
As we have $k=\frac{n-3}{4}$ and $p$ cannot divide $k+2$ and $n+1=4k+4$, we obtain a fixed point also in this case.

As the $G$-action has a fixed point on $Y$, by projecting it down we obtain a fixed point $x\in \overline{Y}$, and let $F\coloneqq\pi^{-1}(x)$. 
By Lemma~\ref{lem:FixedFibre}, this gives a fixed point also on $X$.
\end{proof}

\begin{lemm}\label{lem:FixedFibre}
Let $X$ be a hyper-K\"ahler manifold of $\mathrm{K3}^{[n]}$-type, and let $G$ be a group of automorphisms of $X$ of prime order $p\geq2$.
Let $\pi\colon X\to\overline{X}$ be a Picard rank~1 contraction which is $G$-equivariant.
Let $F$ be a fiber which is fixed by $G$.
Then $G$ has fixed points on $F$.
\end{lemm}

\begin{proof}
By~\cite[Proposition 6.8]{BL}, since the contraction has relative Picard rank~1, $X$ is locally analitically isomorphic near $F$ to a Nakajima quiver variety, which is irreducible and quasi-projective. 
More precisely, by~\cite[Proposition 6.6]{BL}, we can even assume that $X\cong M_{S,\sigma}(\bv)$, for a K3 surface $S$.
We now follow more closely \cite[Section 7]{nakajima}: let $\mathfrak{M}$ be the Nakajima quiver variety containing $F$ and let $\C^*$ act on it as defined in \cite[Equation 7.3.2]{nakajima}, and we denote the action operation by $\diamond$. 
The $\C^*$ fixed point set $\mathfrak{M}^{\C^*}$ of $\mathfrak{M}$ decomposes into smaller varieties $\mathfrak{M}[\rho]$ indexed by some characters $\rho$ of the group associated to the chosen quiver. 
By~\cite[Lemma 7.3.3 \& Proposition 7.3.4]{nakajima}, $\mathfrak{M}[\rho]$ is smooth, connected, projective, its cohomology is all algebraic and it is contained in $F$. 
Now, by~\cite[Theorem 7.3.5]{nakajima} and the Białynicki-Birula decomposition of $\C^*$ actions \cite{Bialynicki-Birula}, $\mathfrak{M}$ decomposes into an $\alpha$-partition (in the sense of~\cite[Section 7]{nakajima}), given by a disjoint union of locally closed subsets $S_\rho$, characterized by the properties that all limits 
\[
\lim_{t\to 0}\,(t\diamond x)\in\mathfrak{M}[\rho],\qquad \text{ for }t\in\C^*\text{ and }x\in S_\rho .
\]
Since $\mathfrak{M}$ is irreducible (and the subsets $S_\rho$ form a $\alpha$-partition), there is a unique open stratum $S_{\rho_{\mathrm{max}}}$. 

Let us now consider the group $G$ acting on $M_{S,\sigma}(\bv)$.
By the actual construction of $\mathfrak{M}$ in terms of Ext-groups, we see that $G$ acts on $\mathfrak{M}$ as well, it leaves $F$ fixed and it commutes with the $\C^*$-action. 
In particular, $G$ acts on the $\C^*$ fixed point set $\mathfrak{M}^{\C^*}$.
As there is a single open stratum $S_{\rho_{\mathrm{max}}}$, the component $\mathfrak{M}[\rho_{\mathrm{max}}]$ must be fixed by $G$. 
Now, as all its cohomology is algebraic and it is smooth projective and connected, a simple application of the Holomorphic Lefschetz Fixed Point Formula to its structure sheaf gives us that there are $G$ fixed points in $\mathfrak{M}[\rho_{\mathrm{max}}]$, hence also in $F$. 
\end{proof}

Analogously, we have the following result.
The general statement is slightly technical to state: hence, we will only deal with the special case of moduli spaces, which in any case will be enough for us.

\begin{prop}\label{prop:contraction again}
Let $(S,\beta)$ be a twisted K3 surface.
Let $G\subset\Aut(\Db(S,\beta))$ be a finite group of prime order $p\geq2$ such that
\[
\widetilde{H}^{1,1}(S,\beta,\Z)=\widetilde{H}(S,\beta,\Z)^G,
\]
and all stability conditions in $\Stab^\dagger(S,\beta)$ are $G$-invariant.
Let $\bv\in\widetilde{H}^{1,1}(S,\beta,\Z)$ be a primitive Mukai vector such that $\bv^2\geq2$.
Let $\sigma\in\Stab^\dagger(S,\beta)$ $\bv$-generic.
Assume that there is primitive class $\bw\in\widetilde{H}^{1,1}(S,\beta,\Z)$, which is spherical or isotropic, and such that
\[
0\leq (\bv,\bw)\leq\frac{\bv^2}{2}.
\]
Assume further that the induced action of $G$ on all moduli spaces $M_{(S,\beta),\sigma'}(\bv')$ has fixed points, for all Mukai vectors $\bv'\in\widetilde{H}^{1,1}(S,\beta,\Z)$ which are primitive and such that $-2\leq\bv'^2<\bv^2$, and for all $\sigma'\Stab^\dagger(S,\beta)$ which are $\bv'$-generic.
Then $\Fix_G(M_{(S,\beta),\sigma}(\bv))$ is nonempty.
\end{prop}

\begin{proof}
The proof is similar to that of Proposition~\ref{prop:contraction}.
We only deal with the case when $\bw$ is isotropic; the spherical case is analogous.
Let us denote $M\coloneqq M_{(S,\beta),\sigma}(\bv)$.
By~\cite{BM:Walls} and Lemma~\ref{lem:BirationalEnriques}, we can assume that $M \to \overline{M}$ is an isotropic contraction induced by $\bw$ and $\sigma$ is also $\bw$- and $(\bv-\bw)$-generic.
Since our manifold is already a moduli space, we can apply Lemma~\ref{lem:UhlenbeckContraction} (or better its proof) without deforming.
Hence, there is a stratum $\overline{Y}\subset\overline{M}$ and a proper birational morphism $Y\to\overline{Y}$ such that $Y$ is isomorphic to the product $M_{(S,\beta),\sigma}(\bw)\times M_{(S,\beta),\sigma}(\bv-\bw)$.

Since everything is $G$-invariant, we can consider the induced action of $G$ on $M_{(S,\beta),\sigma}(\bw)$ and on $M_{(S,\beta),\sigma}(\bv-\bw)$.
By our assumption, we know that $G$ has fixed points on $M_{(S,\beta),\sigma}(\bw)$ and on $M_{(S,\beta),\sigma}(\bv-\bw)$. Notice that if $\bv-\bw$ is not primitive we can argue as in Proposition~\ref{prop:contraction} and consider the deepest stratum of its singular stratification. 
We now conclude by using again Lemma~\ref{lem:FixedFibre} to obtain a fixed point in $M$.
\end{proof}


\section{Proof of the Main Theorem}\label{sec:Proof}

Let $X$ be a smooth projective hyper-K\"ahler manifold of \K3n and let $\varphi$ be an automorphism of finite prime order $p\geq2$.
We denote by $G$ the group generated by $\varphi$.
By Lemma~\ref{lem:GeneralAction}, we can assume that $\mathrm{NS}(X)=H^2(X,\Z)^G$.

We assume first that $p\neq2$.
Proposition~\ref{prop:di questa dovevamo accorgercene} shows that $\varphi$ has fixed points, with the exception of the case $p=3$ and $\rk(H^2(X,\Z)^G)=7$.
We need to analyze this case separately.
By Lemma~\ref{lem:MukaiExtension}, $\varphi$ must map $\bv_X$ into $\bv_X$.
Hence, we obtain a lattice $L=\Lambda^G$ which is 3-elementary (by Corollary~\ref{cor:nElem}), of rank~8, and of signature $(2,6)$.
By Proposition~\ref{prop:Classification}\ref{enum:Classification3}, there are three possibilities for $L$, listed in Table~\ref{tab:1}.
By Lemma~\ref{lem:OrderForEnriques}, we have $\bv^2\equiv2\pmod 6$.
This implies that $\div(\bv_X)=1$.
Hence, we can apply Lemma~\ref{lem:double isotropic}, and deduce that there exists an isotropic vector $\bw\in L$ such that $(\bv_X,\bw)\geq1$ and $(\bv_X,\bw)$ divides 3.

We can then argue by induction on $n$.
The case in which $n=2$ is the content of \cite[Proposition 5.17]{BNWS:SmithTheory}.
Hence, we can assume $n\geq3$.
By Lemma~\ref{lem:UmModuliSpace}, there exist a twisted K3 surface $(S,\beta)$, a primitive Mukai vector $\bv\in\widetilde{H}^{1,1}(S,\beta,\Z)$, and a stability condition $\sigma\in\Stab^\dagger(S,\beta)$ which is $\bv$-generic such that $X=M_{(S,\beta),\sigma}(\bv)$.
Since $\bv_X$ is $G$-invariant, $G$ acts trivially on $\widetilde{H}^{1,1}(S,\beta,\Z)$ and thus it can be realized as a subgroup of the automorphism group of  $(S,\beta)$ with the induced action on $M$.
Since $n\geq5$ (the cases $n=3,4$ can be excluded by Lemma~\ref{lem:OrderForEnriques})
\[
1\leq(\bv,\bw)\leq 3\leq\frac{\bv^2}{2}.
\]
By the inductive hypothesis, we can then apply Proposition~\ref{prop:contraction again} and obtain a fixed point.

We assume $p=2$.
We apply again Proposition~\ref{prop:di questa dovevamo accorgercene}, and we only need to analyze the case where $r\coloneqq\rk(H^2(X,\Z)^G)=10,11$.
We distinguish two cases, according whether the action of $\varphi$ on $\bv_X$ is trivial or not.
Assume first that $\varphi\cdot\bv_X=-\bv_X$.
Hence we obtain that the lattice $L=H^2(X,\Z)^G$ is 2-elementary and of signature $(1,r-1)$.
We can then use Proposition~\ref{prop:Classification2}.
Since $L$ contains an isotropic vector, we can use Lemma~\ref{lem:UmModuliSpace}, and realize $X$ as a moduli space on a twisted K3 surface $(S,\beta)$.
If $L$ contains a vector of square $-2$, then we can apply~\cite[Theorem 5.7(a)]{BM:Walls} and deduce that $X$ has a birational model with a Brill--Noether divisorial contraction (in the sense of Lemma~\ref{lem:DivisorialContractions}).
By using Lemma~\ref{lem:BirationalEnriques}, we can assume that $X$ itself has a Brill--Noether divisorial contraction. 
By Proposition~\ref{prop:contraction}, $G$ has fixed points on $X$.
If $L$ does not contain vectors of square $-2$, then $L\cong U(2)\oplus E_8(-2)$.
This is an explicit construction: see Lemma~\ref{lem:2twistata_double} below.
In particular, again $G$ has fixed points.

Finally, we consider the case when $\varphi\cdot\bv_X=\bv_X$.
Then the lattice $L=\Lambda^G$ is $2$-elementary, of rank $r=11,12$, and of signature $(2,r-2)$.
We use Proposition~\ref{prop:Classification}\ref{enum:Classification1}.

If $\div(\bv_X)=1$, then we use Lemma~\ref{lem:double isotropic}, while $\div(\bv_X)=2$, we use Lemma~\ref{lem:double isotropic 2}, and conclude as in the $p=3$ case, unless $L=U\oplus U(2)\oplus E_8(-2)$. This last case corresponds to the case of an Enriques involution: indeed, by Lemma~\ref{lem:UmModuliSpace}, $X$ is again a moduli space $M_{(S,\beta),\sigma}(\bv)$ on a twisted K3 surface $(S,\beta)$ where $\widetilde{H}^{1,1}(S,\beta,\Z)=U\oplus E_8(-2)$.
Therefore there exists an involution $\iota$ on $S$ without fixed points such that $\beta\in \Br(S,\iota)$ and the involution on $X$ can be identified with the involution induced by $\iota_\bv$.
Therefore, either it has a non empty fixed locus or it is induced by an Enriques involution.

To conclude the proof we are left with the following result:

\begin{lemm}\label{lem:2twistata_double}
Let $(S,\beta)$ be a twisted K3 surface.
Let $\bv\in\widetilde{H}^{1,1}(S,\beta,\Z)$ be a primitive Mukai vector such that $\bv^2\geq2$ and
\[
\bv^\perp\cap \widetilde{H}^{1,1}(S,\beta,\Z)=U(2)\oplus E_8(-2).
\]
Let $\sigma\in\Stab^\dagger(S,\beta)$ be a $\bv$-generic stability condition and let $M\coloneqq M_{(S,\beta),\sigma}(\bv)$.
Then there is at most one involution on $M$ whose action on $\widetilde{H}(S,\beta,\Z)$ fixes exactly $\bv^\perp$ and acts on $\bv$ by $(-1)$.
This involution has fixed points on $M$.
\end{lemm}

\begin{proof}
Since we have a copy of $U(2)$ in $\bv^\perp$, by Lemma~\ref{lem:UmModuliSpace} we can consider a moduli space with respect to a primitive isotropic class in $U(2)$.
By using a Fourier--Mukai transform, we can then assume that $S$ is such a moduli space and that the twist $\beta$ has order at most~$2$.
The K3 surface has then the property that $\NS(S)$ is isometric to either $L_{2d}=(2d)\oplus E_8(-2)$, or to an index two overlattice $L_{\widetilde{2d}}$ of it; here $2d=\bv^2\geq2$.
We write $H$ for the class of square $2d$, and we can assume it is ample.
Then we can assume that the Mukai vector is of the form $(0,H,s)$.
Since $\bv$ is orthogonal to the copy of $U(2)$, we can finally assume that $s=0$, hence we are looking at the Mukai vector $\bv=(0,H,0)$.

Let $f\in\Aut(M)$ be an involution as in the statement.
Let us denote by $\varphi$ the induced isometry on $\widetilde{H}(S,\beta,\Z)$ (which is the extension on the action of $f$ on $H^2(M,\Z)$; see Section~\ref{sec:hk_enriques}).
Then $\varphi(\bv)=-\bv$.
We will now write an explicit anti-autoequivalence $\Phi$ on $\Db(S,\beta)$ such that the action of $\Phi$ on $\widetilde{H}(S,\beta,\Z)$ is given by $-\varphi$, and such that $\Phi(\sigma)=\sigma$. 
Since the action induced by $\Phi$ on $M$ will have fixed points, this will conclude the proof of the lemma.
This will show that $\Phi$ induces an involution on $M$, whose action in cohomology is the same as $f$, and so it coincides with $f$ (see ~\cite[Lemma 3]{Beau:Remarks} and~\cite[Theorem 2.1]{HT}).

By~\cite[Propositions 2.2 \& 2.3]{vGS}, $S$ has a symplectic Nikulin involution, which we denote by $\iota$.
It has the property that its action on $\NS(S)$ fixes $H$ and acts by $(-1)$ on its orthogonal, which is $E_8(-2)$ (since it is symplectic, it acts as the identity on the transcendental lattice as well).
Since $\beta$ has order~$2$ and the action of $\iota$ on the transcendental lattice of $S$ is trivial, it does induce as well an involution $\iota^*$ on the twisted derived category $\Db(S,\beta)$, which preserves twisted coherent sheaves.
We can compose $\iota^*$ with the duality functor $\mathbb{D}\coloneqq RHom(-,\cO_S)[1]$ (which also preserves $\beta$), and obtain an anti-autoequivalence $\Phi\coloneqq \mathbb{D}\circ\iota^*$ which acts in cohomology as $-\varphi$.
We can further assume that the stability condition $\sigma$ is invariant by $\Phi$, and thus induces an involution on $M$ as well, with the same action in cohomology.
This proves the first part of the statement.

To conclude, we have to show that the action of $\Phi$ on $M$ has fixed points.
We divide in two cases, according to the structure of $\NS(S)$.
Let us first consider the case where $\NS(S)=L_{2d}$.
By Lemma~\ref{lem:OrderForEnriques}, we only have to consider the case when $d$ is even.
First of all, we observe that all curves in the linear system $|H|$ are integral.
Indeed, since $H$ is ample, the only possibility for having a reducible curve is if we write $C\in|H|$ as $C_1\cup C_2$, with the class of $C_1$ in $E_8(-2)$, which is impossible as it would be orthogonal to an ample class.
This shows that the polarization $H$ is $\bv$-generic.
Hence, since we are interested in fixed points, by using Lemma~\ref{lem:BirationalEnriques}, we can assume that $M$ consists of torsion $H$-stable twisted sheaf of rank~1, supported on curves in $|H|$.

Since $H$ is $\iota$-invariant, $\iota$ induces a symplectic involution on $M$.
This has fixed points: we want to describe them explicitly.
This is well-known, but we give a sketch of the argument.
We can then use~\cite[Corollary 4.10]{BO:Equivariant}, as in the proof of Proposition~\ref{prop:OS}, and deduce that $\iota^*$ gives an action of $G=\Z/2\Z$ on $\Db(S,\beta)$.
In particular, it makes sense to consider the equivariant category $\mathrm{D}^{\mathrm{b}}_G(S,\beta)$, and we can describe explicitly fixed points by using this category.
Let us denote by $T$ the K3 surface obtained as quotient of the blow-up $\widetilde{S}$ of $S$ in the fixed locus (which consists of~$8$ points) by the induced $G$-action on $\widetilde{S}$:
\[
\xymatrix{
& \widetilde{S}\ar[dl]_{\sigma}\ar[dr]^{\pi}&\\
S&&T.
}
\]
Then we have an equivalence $\Db(T,\beta_T)\cong\mathrm{D}^{\mathrm{b}}_G(S,\beta)$, where $\beta_T$ is the class corresponding to $\beta$ (namely, $\sigma^*\beta=\pi^*\beta_T$; see~\cite[Proposition 2.5]{vGS}). 
Moreover, by~\cite[Proposition 2.7]{vGS}, if we choose an appropriate subset of~$4$ fixed points of $\iota$, we have a correspondence
\[
\sigma^*H=\pi^*H_T+E_1+\dots+E_4,
\]
where $E_i$ denote the corresponding exceptional divisors, and $H_T$ is a big and nef divisor on $T$.
If we choose a smooth curve $C_T$ in the linear system of $|H_T|$ and a line bundle $L_{C_T}$, then if we consider it as a twisted torsion sheaf on $T$, we have that $\sigma_*\pi^*L_{C_T}$ is a fixed point of $\iota^*$ on $M$, supported on a smooth curve $C$ in the linear system $|H|$.

From this we deduce that, up to changing the identification of twisted sheaves supported on $C$ with untwisted ones, we can assume that $\iota^*$ is in fact simply the pull-back by $\iota$ after this identification.
By applying the dual functor, the curve $C$ is still fixed, and the question of finding a fixed point becomes simply the question of finding a line bundle $L_C$ on $C$ with the property that
\[
L_C \otimes\iota^* L_C \cong \omega_C.
\]
Let $\overline{C}=C/\iota$ be the quotient curve and $\overline{\pi}$ the quotient map and let $\omega_{\overline{C}}$ be its canonical line bundle\footnote{Notice that $\overline{C}$ embeds in the canonical surface $S/\iota$, so it has Gorenstein singularities.}. 
By Riemann--Hurwitz, we have that $\omega_C=\pi^*(\omega_{\overline{C}})\otimes \eta$, where $\eta$ is the ramification divisor. 
Being the ramification divisor, there exists a bundle $\xi$ such that $\xi^2=\eta$. 
Notice that $\eta$ is fixed by $\iota$ while $\xi$ and $\iota(\xi)$ differ by a line bundle $\tau$ of degree zero such that $\tau^2=\mathcal{O}_C$ and $\iota(\tau)=\tau$. 
Let $\lambda$ be such that $\lambda^2=\tau$ and $\iota(\lambda)=\lambda$.
Notice that any section of $\overline{\pi}^*(\omega_{\overline{C}})$ can be written as $a_1p_1+\dots +a_kp_k+a_1q_1+\dots +a_kq_k+2b_1r_1+\dots +2b_sr_s$ where $q_i=\iota(p_i)$. Let $L=\mathcal{O}_C(a_1p_1+\dots +a_kp_k+b_1r_1+\dots +b_sr_s)$ be a line bundle. Then we have
\[
(L\otimes \xi\otimes \lambda)\otimes \iota(L\otimes \xi\otimes \lambda)=\omega_C,
\]
which gives the desired fixed point.

Let us analyze now the case with $\NS(S)\cong L_{\widetilde{2d}}$. 
Let $C=C_1\cup C_2$ be a reducible element in $|H|$, where $C_1$ has class $H_1\coloneqq\frac{H+D}{2}$ and $C_2$ has class $\iota(H_1)=\frac{H-D}{2}$. 
In this case $H$ is no longer $\bv$-generic, and we will produce a fixed point in the singular moduli space $M_{(S,\beta),H}(0,H,0)$, of which $M$ is a resolution, and conclude by Lemma~\ref{lem:FixedFibre} (in fact, in this case the fibers are simply projective spaces) to obtain a fixed point in $M$, thus proving our claim.
The dual functor $\mathbb{D}$ acts on objects supported on curves by fixing their support and with an invariant lattice on the moduli space of rank~$2$\footnote{Dualization is an anti-autoequivalence, so its induced action on a moduli space fixes only the classes orthogonal to $H^2(S,\Z)$, which is a two dimensional lattice isometric to $U(2)$ due to our choice of $\beta$.}, so by Proposition~\ref{prop:di questa dovevamo accorgercene} there exists a fixed point $L$ for the action of $\mathbb{D}$ on $M_{(S,\beta),H}(0,H_1,0)$. 
Let us consider the object
\[
L\oplus \iota(L)\subset M_{(S,\beta),H}(0,H_1,0)\times M_{(S,\beta),H}(0,H_2,0)\subset \Sing\left(M_{(S,\beta),H}(0,H,0)\right).
\]
By construction this object is fixed by $\Phi$, as we wanted.
\end{proof}


\end{document}